\documentclass[11pt,a4paper]{article}
\usepackage[T1]{fontenc}
\usepackage[utf8]{inputenc}
\usepackage{lmodern}
\input{glyphtounicode}
\usepackage{amsmath,amssymb,amsthm,mathtools}
\usepackage[a4paper,margin=23.5mm]{geometry}
\usepackage{enumitem,booktabs,needspace,etoolbox,tikz,xurl}
\usetikzlibrary{arrows.meta,decorations.pathreplacing}
\definecolor{Qink}{HTML}{172938}
\definecolor{Qrule}{HTML}{4E6170}
\definecolor{Qone}{HTML}{006A74}
\definecolor{Qtwo}{HTML}{A84618}
\definecolor{Qfog}{HTML}{D1DDE4}
\usepackage[expansion=false]{microtype}
\usepackage[hidelinks,unicode,hyperfootnotes=false,bookmarksnumbered]{hyperref}
\hypersetup{pdftitle={Branched Covers of Spheres without Quasiregular Representatives},
  pdfauthor={ Cui Xin Yu},pdflang={en},
  pdfkeywords={branched covers, quasiregular mappings, winding maps, bounded turning, homology}}
\allowdisplaybreaks[1]
\setlist[enumerate]{label=\textup{(\roman*)},leftmargin=2.6em,itemsep=0.2em,topsep=0.3em}
\theoremstyle{plain}
\newtheorem{theorem}{Theorem}[section]
\newtheorem{lemma}[theorem]{Lemma}
\newtheorem{proposition}[theorem]{Proposition}
\newtheorem{corollary}[theorem]{Corollary}
\theoremstyle{remark}
\newtheorem*{remark}{Remark}
\numberwithin{equation}{section}
\BeforeBeginEnvironment{theorem}{\Needspace{16\baselineskip}}
\BeforeBeginEnvironment{lemma}{\Needspace{7\baselineskip}}
\BeforeBeginEnvironment{proposition}{\Needspace{8\baselineskip}}
\BeforeBeginEnvironment{corollary}{\Needspace{6\baselineskip}}
\BeforeBeginEnvironment{proof}{\Needspace{3\baselineskip}}

\DeclareMathOperator{\diam}{diam}
\DeclareMathOperator{\dist}{dist}
\DeclareMathOperator{\Mod}{Mod}
\newcommand{\R}{\mathbb R}
\newcommand{\C}{\mathbb C}
\newcommand{\Sn}{\mathbb S^n}

\newcommand{\Lip}{\operatorname{Lip}}
\newcommand{\vol}{\operatorname{vol}}
\newcommand{\paperdoi}[1]{\href{https://doi.org/#1}{DOI: \nolinkurl{#1}}}

\makeatletter
\renewcommand{\@maketitle}{%
  \newpage\null\vskip 1.4em%
  \begin{center}%
    {\Large\bfseries\@title\par}%
    \ifx\@author\@empty\else
      \vskip 1.5em%
      {\normalsize\lineskip .5em\begin{tabular}[t]{c}\@author\end{tabular}\par}%
    \fi
  \end{center}%
  \par\vskip .7em}

\makeatother
\title{Branched Covers of Spheres without \\
Quasiregular Representatives}
\author{ Cui  Xin Yu$^1$\\[0.6em]
\small $^1$School of Science, Zhejiang Sci-Tech University, Hangzhou 310018, China\\
\footnotesize E-mail: 
\href{mailto:Cuixinyu0727@163.com}{Cuixinyu0727@163.com}.}
\date{}

\begin{document}

\maketitle

\begin{abstract}
We answer Question~28 of Heinonen and Semmes and the subdomain
question of Martio, Rickman and V\"ais\"al\"a in the negative.
For all integers $n\geq3$ and $d\geq4$, we construct a Lipschitz
branched self-cover $F$ of $\mathbb S^n$ of degree $d$ with a
double winding model at every branch point. There are two distinct
branch points in one fiber such that no restriction of $F$ to a
domain containing both is topologically equivalent to a
quasiregular map.
Degree four is optimal among branched self-covers of $\mathbb S^3$
with local winding models. Given any nondecreasing function
$\Phi:[1,\infty)\to[0,\infty)$, we can choose $F$ so that
$\Phi(K_O(\cdot,F))$ is integrable, where $K_O(\cdot,F)$ denotes
the outer distortion of $F$.
For proper quasiregular maps with a full winding model, we prove
a linear filling radius bound for reduced cycles in the branch-value
set with coefficients modulo any prime dividing the winding order.
\end{abstract}


\section{Introduction and main results}\label{sec:introduction}

By Sto\"{\i}low's factorization theorem, every branched cover
between planar domains factors as a homeomorphism followed by a
holomorphic map \cite{LuistoPankka2020}. In dimensions $n\geq3$,
we study whether a branched cover can be made quasiregular by
independent changes of coordinates in the source and target.

A \emph{branched cover} $f$ is a continuous, open, discrete,
sense-preserving map. Its \emph{branch set} $B_f$ consists of the
points at which $f$ fails to be a local homeomorphism. We call
$f(B_f)$ the \emph{branch-value set} and write $i(x,f)$ for the
local index of $f$ at $x$.
Let $X,Y,D,E$ be domains in $\Sn$, possibly the whole sphere.
Maps $f:X\to Y$ and $q:D\to E$ are \emph{topologically equivalent}
if there are homeomorphisms $g:D\to X$ and $h:Y\to E$ such that
\begin{equation}\label{eq:representative}
 q=h\circ f\circ g.
\end{equation}
If $q$ is quasiregular, we call it a \emph{quasiregular representative}
of $f$.

In 1971, Martio, Rickman and V\"ais\"al\"a
\cite[Section~4.11]{MartioRickmanVaisala1971} constructed, for each
$n\geq3$, an open discrete map without a quasiregular representative.
In their example the minimum local index along the branch set tends
to infinity on a sequence of subdomains. On each relatively compact
subdomain the local index is bounded. They asked whether every open
discrete map $f:\Omega\to\R^n$ on a domain $\Omega\subseteq\R^n$
admits a quasiregular representative on each subdomain $G$ with
$\overline G\subset\Omega$.
In 1997, Heinonen and Semmes \cite[Question~28]{HeinonenSemmes1997}
asked whether every branched self-cover of $\Sn$, $n\geq3$, admits
a quasiregular representative. Here $g$ and $h$ in
\eqref{eq:representative} are independent self-homeomorphisms of
$\Sn$. For the three-dimensional case see \cite{HeinonenRickman1998}
and \cite[Remark~7.1]{LuistoPrywes2021}. For a survey see
\cite[Section~8]{DavidPankkaTyson2026}.

We answer both questions in the negative. Our counterexamples
have finite multiplicity and admit quasiregular representatives
near every point. Yet at two branch points in the same fiber no
single choice of target coordinates works for both restrictions,
even with independent source coordinates.

Luisto and Prywes \cite[Theorem~1.2]{LuistoPrywes2021} proved
that a branched self-cover $F$ of $\Sn$ has a piecewise linear
representative if $F(B_F)$ lies in a simplicial $(n-2)$-complex.
In Theorem~\ref{thm:main-existence}, the image of each component
of $B_F$ can be straightened separately by an ambient homeomorphism.
The obstruction lies in the relative position of two of these
images.
Two branch points in one fiber force the degree to be at least
four, since each has local index at least two.

Identify $\Sn$ with the one-point compactification of
$\C\times\R^{n-2}$ and put $P=\{0\}\times\R^{n-2}$ and
$P^*=P\cup\{\infty\}$. For an integer $m\geq2$, define the
\emph{winding map of order $m$} by
\[
 W_m(re^{i\theta},u)=(re^{im\theta},u),\qquad
 W_m(0,u)=(0,u),\qquad W_m(\infty)=\infty.
\]
A branched cover $F$ has a \emph{local winding model} at $x\in B_F$
if, in local topological coordinates centered at $x$ and $F(x)$,
it agrees with $W_m$ for some $m\geq2$. Then $m=i(x,F)$. An embedded
$(n-2)$-sphere in $\Sn$ is \emph{ambiently standard} if a
homeomorphism of $\Sn$ carries it onto $P^*$.

For a locally Lipschitz map $F:X\to Y$ between domains in $\R^n$
or $\Sn$ with $J_F>0$ almost everywhere, write
\[
 K_O(x,F)=\frac{\|DF(x)\|^n}{J_F(x)},\qquad
 K_O(F)=\operatorname*{ess\,sup}_{x\in X}K_O(x,F)
\]
for the outer distortion function and the outer dilatation,
respectively. Set $K_O(x,F)=1$ on the exceptional null set.
Unless otherwise specified, we use the Euclidean metric on $\R^n$
and the round metric on $\Sn$. We write $\vol$ for round volume
and use the embedding $\Sn\subset\R^{n+1}$ for Sobolev norms.

\begin{theorem}\label{thm:main-existence}
Let $n\geq3$ and $d\geq4$ be integers, and let
$\Phi:[1,\infty)\to[0,\infty)$ be finite-valued and nondecreasing.
There exist a Lipschitz branched cover $F:\Sn\to\Sn$ of degree $d$
and distinct branch points $x_1,x_3$ with $F(x_1)=F(x_3)$ such that
for every domain $U\subseteq\Sn$ containing both points, the
restriction $F|_U:U\to F(U)$ has no quasiregular representative.
Moreover, the following hold.
\begin{enumerate}
\item Every branch point has local model $W_2$. The branch set
$B_F$ is the disjoint union of $d-1$ embedded $(n-2)$-spheres.
The map $F$ takes each of them homeomorphically onto an ambiently
standard sphere. The image spheres are distinct, and exactly one
pair intersects.

\item The Jacobian $J_F$ is positive almost everywhere.
The outer distortion function $K_O(\cdot,F)$ is locally
essentially bounded on $\Sn\setminus\{x_3\}$ and satisfies
\begin{equation}\label{eq:main-integrability}
 K_O(F)=\infty,\qquad
 \int_{\Sn}\Phi(K_O(x,F))\,d\vol(x)<\infty.
\end{equation}

\item There exists a sequence of quasiregular covers
$F_N:\Sn\to\Sn$ of degree $d$ with
$\sup_N\Lip(F_N)<\infty$, $B_{F_N}=B_F$ and
$i(x,F_N)=i(x,F)$ for all $x\in\Sn$.
As $N\to\infty$,
\[
 \begin{gathered}
 \|F_N-F\|_\infty+\|F_N-F\|_{W^{1,p}(\Sn)}
 \longrightarrow0
 \qquad\text{for every }1\leq p<\infty,\\
 \Phi(K_O(\cdot,F_N))\xrightarrow{L^1(\Sn)}
 \Phi(K_O(\cdot,F)),
 \qquad K_O(F_N)\longrightarrow\infty.
 \end{gathered}
\]
\end{enumerate}
\end{theorem}

Taking $U=\Sn$ in Theorem~\ref{thm:main-existence} answers
Question~28 of Heinonen and Semmes. Proposition~\ref{prop:euclidean-subdomain}
gives a Lipschitz open discrete map $f:B(0,2)\to\R^n$ whose
restriction to $B(0,1)$ has no quasiregular representative.
This answers the question of Martio, Rickman and V\"ais\"al\"a
even for concentric balls.

Degree four is optimal among branched self-covers of $\mathbb S^3$
with local winding models. Proposition~\ref{prop:low-degree-three}
shows that every such cover of degree at most three admits a
quasiregular representative.
The cover $F$ may depend on $\Phi$. For instance, we may take
$\Phi(t)=\exp(\lambda t^\nu)$ for any prescribed $\lambda,\nu>0$.

The geometric obstruction in Theorem~\ref{thm:main-existence}
concerns the branch values of quasiregular maps. In dimension
three, Martio, Rickman and V\"ais\"al\"a
\cite[Theorem~3.30]{MartioRickmanVaisala1971} considered a
quasiregular map $f$ and a neighborhood $U$ of $x\in B_f$ such
that a homeomorphism of $f(U)$ onto a ball takes $f(x)$ to its
center and $f(B_f\cap U)$ to a diameter. They proved that, after
shrinking $U$, both $B_f\cap U$ and $f(B_f\cap U)$ are arcs of
bounded oscillation.
In particular, nearby points on the image arc can be joined along
it by a path of diameter at most a constant times their distance.
This \emph{local bounded turning} property has a homological
interpretation. If $a$ and $b$ lie on the arc in a sufficiently
small ball $B(a,r)$, the reduced $0$-cycle $[b]-[a]$ bounds a
$1$-chain on the arc in a fixed dilate of the ball. Our second
theorem gives a filling estimate in every degree for the
following class of maps.

Let $U,V$ be domains in topological $n$-manifolds and let $m\geq2$
be an integer. A map $p:U\to V$ has a \emph{full winding model
of order $m$} if there are an open set $O\subseteq\C\times\R^{n-2}$
and homeomorphisms
\[
 \alpha:U\longrightarrow W_m^{-1}(O),\qquad
 \beta:V\longrightarrow O
\]
such that
\begin{equation}\label{eq:model}
 \beta\circ p=W_m\circ\alpha.
\end{equation}
The word \emph{full} refers to the equality
$\alpha(U)=W_m^{-1}(O)$. Each branch value has a unique preimage
in $U$.

We write $D\Subset U$ if $\overline D$ is compact and contained in
$U$. We denote reduced singular homology by $\widetilde H_i$ and
the outer dilatation of $p$ by $K_O(p)$. For a prime $\ell$, let
$\mathbb F_\ell$ be the field with $\ell$ elements.

\begin{theorem}\label{thm:homological-vanishing}
Let $n\geq3$ and $m\geq2$ be integers. Let $p:U\to V$ be a proper
surjective quasiregular map between domains in $\R^n$ with a full
winding model of order $m$, and set $A=p(B_p)$. There exists a constant
$C=C(n,m,K_O(p))\geq1$ such that for every compact set $K\Subset V$
there is $r_K>0$ with the following property. If $a\in A\cap K$ and
$0<r<r_K$, then $B(a,Cr)\Subset V$ and the inclusion induces the zero
map
\begin{equation}\label{eq:main-homology-vanishing}
 \widetilde H_i(A\cap B(a,r);\mathbb F_\ell)
 \longrightarrow
 \widetilde H_i(A\cap B(a,Cr);\mathbb F_\ell)
\end{equation}
for every prime $\ell$ dividing $m$ and every $i\geq0$.
\end{theorem}

Thus every reduced $i$-cycle in $A\cap B(a,r)$ bounds an
$(i+1)$-chain in $A\cap B(a,Cr)$ over the same field. The
\emph{filling radius} of the cycle about $a$ is the infimum of
the radii $R$ for which it bounds in $A\cap B(a,R)$. This bound
is uniform in $i$ and $\ell$.
We prove Theorem~\ref{thm:homological-vanishing} by combining
modulus estimates for path families with a homological argument
based on the cyclic symmetry of $W_m$.

For Theorem~\ref{thm:main-existence} we need only the case $m=2$,
$i=0$ of Theorem~\ref{thm:homological-vanishing}. Near $x_1$ and
$x_3$, the map $F$ restricts to two branched double covers of
the same ball. A quasiregular representative would force both
branch-value sets to have local bounded turning in the same
target coordinates.
We prescribe different orders for their common level sets.
A packing argument shows that these orders preclude simultaneous
local bounded turning.

The same argument rules out representatives of bounded length
distortion for $F$ when both spheres carry compatible quasiconvex,
linearly locally contractible metrics and the target is locally
doubling. For $n\geq4$, we also construct a quasiconvex branch-value set
for which the linear filling radius bound fails in degree $n-3$.

Section~\ref{sec:quantitative-topology} proves
Theorem~\ref{thm:homological-vanishing}. In
Section~\ref{sec:single-point-patches} we construct the two local
branch-value sets. In Section~\ref{sec:prescribed-degree} we prove
Theorem~\ref{thm:main-existence} and derive the Euclidean
counterexample. Section~\ref{sec:degree-regularity} treats the
degree bound and Lipschitz coordinates and shows that covers
admitting quasiregular representatives are not closed under
composition. Section~\ref{sec:metric} deals with bounded length
distortion and higher-dimensional fillings.

\section{Quantitative homology of branch values}\label{sec:quantitative-topology}

Let $p:U\to V$ be as in Theorem~\ref{thm:homological-vanishing} and
set $A=p(B_p)$. For $a\in A$ and $s>0$ with $B(a,s)\Subset V$, write
\[
 T_s=B(a,s),\qquad X_s=p^{-1}(T_s).
\]
We first show that $X_s$ lies in a Euclidean ball contained in
$X_{\Lambda s}$ for all sufficiently small $s$. We then use the
cyclic action on the source to deduce the corresponding homology
estimate for $A\cap T_s$.

\subsection{Winding maps and path modulus}\label{subsec:notation}

The winding map $W_m$ preserves the Euclidean norm and is positively
homogeneous of degree one. It therefore commutes with the inversion
$X\mapsto X/|X|^2$, so the same local model holds at infinity. Thus
\[
 B_{W_m}=W_m(B_{W_m})=P^*,\qquad i(x,W_m)=m\quad(x\in P^*).
\]
By the full winding model \eqref{eq:model},
\[
 A=\beta^{-1}(O\cap P),\qquad
 p^{-1}(A)=B_p=\alpha^{-1}(O\cap P).
\]
In particular, $A$ is relatively closed in $V$, and
$p|_{B_p}:B_p\to A$ is a homeomorphism. The map
$p:U\setminus B_p\to V\setminus A$ is a cyclic $m$-sheeted covering.
Thus every $a\in A$ has a unique preimage in $U$, and every fiber
of $p$ has at most $m$ points.

All balls in this section are Euclidean. A map is proper if the
preimage of every compact set is compact. A nonconstant continuous
map $p:U\to\R^n$ on a domain $U\subseteq\R^n$ is quasiregular if
$p\in W^{1,n}_{\mathrm{loc}}(U,\R^n)$ and, for some $K\geq1$,
\begin{equation}\label{eq:distortion}
 \|Dp(x)\|^n\leq KJ_p(x)
 \qquad\text{for almost every }x\in U.
\end{equation}
Here $\|\cdot\|$ is the operator norm, $J_p=\det Dp$, and $K_O(p)$
is the least $K$ in \eqref{eq:distortion}. On spherical domains we
use the same definition in orientation-preserving conformal charts
with a uniform constant $K$. For local indices and covering theory
we follow Rickman \cite{Rickman1993}.

For a path family $\Gamma$ in $\R^n$, its $n$-modulus is
\[
 \Mod_n\Gamma=\inf_\rho\int_{\R^n}\rho^n\,dx,
\]
where the infimum is over nonnegative Borel functions $\rho$ such
that $\int_\gamma\rho\,ds\geq1$ for every locally rectifiable
$\gamma\in\Gamma$. We write $\Gamma(E_0,E_1;G)$ for the family of
paths in $G$ joining $E_0$ to $E_1$.

\subsection{Uniform control of full preimages}\label{subsec:full-preimages}

We adapt the modulus argument of Martio, Srebro and V\"ais\"al\"a
\cite[Lemma~2.3]{MartioSrebroVaisala1999} to make the dependence
of the enlargement factor on $m$ and $K_O(p)$ explicit.

\begin{lemma}\label{lem:preimage}
There exists $\Lambda=\Lambda(n,m,K_O(p))>2$ such that for every
compact $K\Subset V$ there is $s_0=s_0(p,K)>0$ with the following
property. If $a\in A\cap K$ and $0<s<s_0$, then
$B(a,\Lambda s)\Subset V$ and there is a Euclidean ball $D\Subset U$
such that
\begin{equation}\label{eq:homology-full-preimage}
 X_s\subset D\subset X_{\Lambda s}.
\end{equation}
\end{lemma}

\begin{proof}
We may assume $A\cap K\ne\varnothing$. Choose $r_0>0$ so that the
closed $r_0$-neighborhood of $K$ is compactly contained in $V$.
For $a\in A\cap K$ and $0<s<r_0$, let
\[
 p^{-1}(a)=\{x\},\qquad R=\sup_{\xi\in X_s}|\xi-x|.
\]
Since $X_s$ is open and $p$ is proper, $0<R<\infty$. Each component
of $X_s$ is open and relatively closed in $X_s$, so the restriction
of $p$ to that component is open and proper as a map into $T_s$.
Its image is therefore both open and closed in $T_s$. Every component
must consequently contain $x$, and hence $X_s$ is connected.

We claim that $R\to0$ uniformly for $a\in A\cap K$ as $s\downarrow0$.
Otherwise, there would be $a_j\in A\cap K$, $s_j\downarrow0$ and
points $x_j,\xi_j\in U$ with
\[
 p(x_j)=a_j,\qquad |p(\xi_j)-a_j|<s_j,\qquad
 |x_j-\xi_j|\geq\varepsilon
\]
for some $\varepsilon>0$. For large $j$, both points lie in the
preimage of the closed $r_0$-neighborhood of $K$, which is compact
by properness. Passing to a subsequence yields distinct limits in
$U$ with the same image in $A\cap K$, a contradiction.

By the Loewner property of $\R^n$
\cite[Definition~3.1 and Section~6.1]{HeinonenKoskela1998},
there is a constant $b_n>0$ such that for disjoint nondegenerate
continua $E_0,E_1\subset\R^n$,
\begin{equation}\label{eq:euclidean-loewner-lower-bound}
 \frac{\dist(E_0,E_1)}{\min\{\diam E_0,\diam E_1\}}\leq4
 \quad\Longrightarrow\quad
 \Mod_n\Gamma(E_0,E_1;\R^n)\geq b_n.
\end{equation}
Let $\omega_{n-1}$ be the area of the unit sphere in $\R^n$.
Choose $M>5$ so that
$\omega_{n-1}(\log(M/3))^{1-n}<b_n/2$ and put
\begin{equation}\label{eq:preimage-factor}
 \Lambda=4\exp\left[
 \left(\frac{2mK_O(p)\omega_{n-1}}{b_n}\right)^{1/(n-1)}\right].
\end{equation}
Since $p^{-1}(A\cap K)$ is compact and $R\to0$ uniformly, we can
choose $s_0>0$ so that for $a\in A\cap K$ and $0<s<s_0$,
\begin{equation}\label{eq:uniform-source-neighborhoods}
 \overline B(x,MR)\subset U,\qquad \Lambda s<r_0.
\end{equation}

Fix such $a$ and $s$, and set $D=B(x,2R)$ and
$L=\max_{\xi\in\overline D}|p(\xi)-a|$. We have $X_s\subset D$,
so it suffices to prove $L<\Lambda s$. Assume $L>2s$, since
otherwise the assertion is immediate.

Join $x$ to a point of $X_s\setminus\overline B(x,R/2)$ by a path
in $X_s$ and let $E_0$ be its trace. Choose $b\in\overline D$
with $|p(b)-a|=L$. The component of
$\{\xi\in U:|p(\xi)-a|>L/2\}$ containing $b$ cannot be contained
in $\overline B(b,R)$. Indeed, by \eqref{eq:uniform-source-neighborhoods}
this closed ball is compactly contained in $U$. If the component
were contained in it, $|p-a|$ would equal $L/2$ on the boundary of
the component and attain its maximum in the interior, contradicting
the openness of $p$. In this component take a path from $b$ to a
point outside $\overline B(b,R)$, and let $E_1$ be its trace up to
the first intersection with $\partial B(b,R)$. Then
\begin{equation}\label{eq:image-continua-separation}
 \begin{gathered}
 E_0,E_1\subset\overline B(x,3R),\qquad
 \diam E_0\geq R/2,\qquad \diam E_1\geq R,\\
 \dist(E_0,E_1)\leq |x-b|\leq2R,\\
 p(E_0)\subset B(a,s),\qquad
 p(E_1)\subset V\setminus\overline B(a,L/2).
 \end{gathered}
\end{equation}
In particular, the continua are disjoint and satisfy
\eqref{eq:euclidean-loewner-lower-bound}.

We use the following annulus estimate twice. If every path in a
family crosses the annulus $h<|z-y|<t$ from one boundary sphere
to the other, then $1/(|z-y|\log(t/h))$ on the annulus, extended
by zero elsewhere, is admissible. Polar integration gives the upper
bound $\omega_{n-1}(\log(t/h))^{1-n}$ for the $n$-modulus.

Put $\mathcal G=\Gamma(E_0,E_1;U)$. Every path joining the continua
in $\R^n$ that is not contained in $U$ crosses the annulus centered
at $x$ with radii $3R$ and $MR$. By subadditivity and
\eqref{eq:euclidean-loewner-lower-bound},
\begin{equation}\label{eq:source-domain-modulus-lower-bound}
 \Mod_n\mathcal G\geq b_n-\omega_{n-1}(\log(M/3))^{1-n}>b_n/2.
\end{equation}
By \eqref{eq:image-continua-separation}, every path in $p\mathcal G$
crosses the annulus centered at $a$ with radii $s$ and $L/2$.
The full winding model gives multiplicity at most $m$.
The outer modulus inequality \cite[Theorem~4.1]{HolopainenPankka2007}
therefore gives
\begin{equation}\label{eq:target-annulus-modulus-upper-bound}
 \Mod_n\mathcal G\leq mK_O(p)\Mod_n(p\mathcal G)
 \leq mK_O(p)\omega_{n-1}\bigl(\log(L/(2s))\bigr)^{1-n}.
\end{equation}
Combining \eqref{eq:source-domain-modulus-lower-bound} and
\eqref{eq:target-annulus-modulus-upper-bound} gives
\[
 \frac{L}{s}\leq 2\exp\left[
 \left(\frac{2mK_O(p)\omega_{n-1}}{b_n}\right)^{1/(n-1)}\right]
 =\frac{\Lambda}{2}.
\]
Thus $D\subset X_{\Lambda s}$, and $B(a,\Lambda s)\Subset V$ by
\eqref{eq:uniform-source-neighborhoods}.
\end{proof}

\subsection{Quantitative vanishing of branch-value homology}
\label{subsec:homological-vanishing}

For sufficiently small $s$, \eqref{eq:homology-full-preimage}
shows that $X_s\hookrightarrow X_{\Lambda s}$ factors through a contractible
space. To pass from $X_s$ to $A\cap T_s$, we use the action of the
cyclic group of order $m$. The action fixes $B_p$ pointwise and is
free on its complement. The following construction uses these two
types of orbits, as in Smith theory \cite[Chapter~IV]{May1996}.

Fix a prime $\ell\mid m$. Throughout this subsection we take homology
with coefficients in $\mathbb F_\ell$ and follow the conventions of
\cite[Chapter~2]{Hatcher2002}. The next lemma uses only the full
winding model \eqref{eq:model}.

\begin{lemma}\label{lem:cyclic-chain-model}
For each open set $T\subset V$ there are chain complexes $D_*(T)$,
$C_*(T)$ and $C_*(T,T\cap A)$, concentrated in degrees $0,\ldots,n$,
that compute the singular homology of $p^{-1}(T)$, $T$ and the pair
$(T,T\cap A)$, respectively. They are natural under inclusions of
open sets. Let $g$ be the chain map on $D_*(T)$ induced by rotation
through $2\pi/m$ in the winding coordinates. Put
\[
 \begin{gathered}
 u=1-g,\qquad v=1+g+\cdots+g^{m-1},\\
 U'_*(T)=uD_*(T),\qquad E_*(T)=vD_*(T),\qquad Z_*(T)=u^2D_*(T).
 \end{gathered}
\]
Projection gives a short exact sequence
\begin{equation}\label{eq:cyclic-projection}
 0\longrightarrow U'_*(T)\longrightarrow D_*(T)
 \xrightarrow{\,p_\#\,}C_*(T)\longrightarrow0,
\end{equation}
and there is a chain isomorphism
\begin{equation}\label{eq:cyclic-relative}
 E_*(T)\cong C_*(T,T\cap A).
\end{equation}
We also have the short exact sequences
\begin{equation}\label{eq:cyclic-sequences}
 \begin{aligned}
 0&\longrightarrow E_*(T)\longrightarrow U'_*(T)
      \xrightarrow{\,u\,}Z_*(T)\longrightarrow0,\\
 0&\longrightarrow Z_*(T)\longrightarrow U'_*(T)
      \xrightarrow{\,\pi\,}E_*(T)\longrightarrow0,
      \qquad \pi(uc)=vc.
 \end{aligned}
\end{equation}
All these maps commute with those induced by inclusions of open sets.
\end{lemma}

\begin{proof}
Work in the coordinates $\alpha$ and $\beta$ of \eqref{eq:model}.
For each integer $q\geq0$, let $K_q$ consist of the closed
dyadic $n$-cubes of side $2^{-q}$ contained in $\beta(T)$ and
all their faces. Since $P$ is a coordinate plane of the grid,
$K_q\cap P$ is a subcomplex. We use the same notation for a
complex and its underlying space.

Put $\widetilde K_q=W_m^{-1}(K_q)$. The projection of each closed
cell of $K_q$ onto the normal plane $\C$ lies in a closed quadrant.
On this quadrant the $m$ inverse angular branches extend continuously
over the origin. Thus a cell contained in $P$ has a single fixed lift.
Every other cell has $m$ lifts, each mapped homeomorphically onto the
cell. Their interiors are disjoint, and the lifts coincide on the
faces contained in $P$. On a common face not contained in $P$, the two
families of branches agree up to permutation, since the part of
the face off $P$ is connected. The lifts therefore form a cell
structure on $\widetilde K_q$. Fix orientations on the cells of
the dyadic grid and orient the lifts by projection.

The inclusions $K_q\hookrightarrow K_{q+1}$ and
$\widetilde K_q\hookrightarrow\widetilde K_{q+1}$ are cellular.
The induced chain maps send each oriented cell to the signed sum
of its subcells of the same dimension. These subdivision maps
commute with projection and rotation. Define
\[
 \begin{aligned}
 &D_*(T)=\varinjlim_q C_*^{\mathrm{cell}}(\widetilde K_q),\qquad
 C_*(T)=\varinjlim_q C_*^{\mathrm{cell}}(K_q),\\
 &C_*(T,T\cap A)=\varinjlim_q C_*^{\mathrm{cell}}(K_q,K_q\cap P).
 \end{aligned}
\]
All three complexes vanish above degree $n$. Every compact subset
of $\beta(T)$ lies in $K_q$ for all sufficiently large $q$, since
the cube diameters tend to zero. The same holds for compact subsets
of $W_m^{-1}(\beta(T))$ by projection. Since singular chains have
compact support, the singular chain complexes of these spaces are
the filtered direct limits of the singular chain complexes at the
individual stages. The same argument applies to the pair
$(\beta(T),\beta(T)\cap P)$. Exactness of filtered direct limits
and the natural isomorphism between cellular and singular homology
at each stage give the asserted identifications.

We verify the chain maps at each stage, writing $D$ for the cellular
chains of $\widetilde K_q$ in a fixed degree. On a free
orbit, the differences of consecutive cells span the subspace of
vectors whose coefficients sum to zero. This subspace is both the
image of $u$ and the kernel of $v$. The orbit sum spans both the
kernel of $u$ and the image of $v$. On a fixed
cell, $u=0$ and $v=m=0$ in $\mathbb F_\ell$. Projection sums the
coefficients on each free orbit and is the identity on fixed cells.
It is surjective with kernel $uD$, giving \eqref{eq:cyclic-projection}.

Send each target cell not contained in $P$ to the sum of its lifts.
For a face not contained in $P$, each lift of the face occurs once
with the incidence sign of the target face. A face contained in $P$
occurs with coefficient $\pm m=0$. Thus this map respects boundaries
and identifies the relative chains with $vD$, proving
\eqref{eq:cyclic-relative}.

Since $\ell\mid m$, each free orbit sum lies in $uD$. The orbit
calculation gives
\[
 vD\subset uD,\qquad \ker(u|_{uD})=vD,\qquad u(uD)=u^2D,
\]
which proves the first sequence in \eqref{eq:cyclic-sequences}.
For the second sequence, $\ker u$ is spanned by fixed cells and
free orbit sums. The map $v$ kills the former since $\ell\mid m$
and the latter since $v^2=mv=0$. Thus $\pi(uc)=vc$ defines a
surjective chain map. Since $\ker v$ is the sum of $uD$ and the
span of the fixed cells, $\ker\pi=u(\ker v)=u^2D$.

The grids are the same for all open sets $T$. Both projection and
the sum of lifts commute with subdivision and inclusion, as do the
maps defined by $u$ and $v$. Passing to the direct limit preserves
exactness and gives the stated naturality.
\end{proof}

For $a\in A$ and $T_r=B(a,r)\Subset V$, the ball $T_r$ is
contractible and $T_r\cap A$ is nonempty. The long exact sequence
of \eqref{eq:cyclic-projection} and the reduced exact sequence of
the pair $(T_r,T_r\cap A)$, together with \eqref{eq:cyclic-relative},
give natural isomorphisms for $j\geq1$,
\begin{equation}\label{eq:cyclic-ball-homology}
 H_j(U'_*(T_r))\cong H_j(X_r;\mathbb F_\ell),\qquad
 H_j(E_*(T_r))\cong\widetilde H_{j-1}(T_r\cap A;\mathbb F_\ell).
\end{equation}
For $j=1$ the second isomorphism follows from
\[
 \ker\bigl[H_0(T_r\cap A)\longrightarrow H_0(T_r)\bigr]
 =\widetilde H_0(T_r\cap A).
\]
For $m=2$, we have $u=v$ over $\mathbb F_2$, so $U'_*=E_*$. Taking
$j=i+1$ in \eqref{eq:cyclic-ball-homology} gives
\begin{equation}\label{eq:double-transfer}
 \widetilde H_i(A\cap T_r;\mathbb F_2)
 \cong H_{i+1}(X_r;\mathbb F_2),\qquad i\geq0.
\end{equation}
This isomorphism is natural under enlargement of the ball.
For general $m$, the two exact sequences in \eqref{eq:cyclic-sequences}
allow us to pass from degree $j$ to degree $j+1$ at the cost of
one enlargement. We formulate this step for nested open sets for
later use in Section~\ref{subsec:metric-homology}.

\begin{lemma}\label{lem:homology-descent}
Let $(T_s)_{0<s<R}$ be an increasing family of open subsets of $V$.
In the notation of Lemma~\ref{lem:cyclic-chain-model}, suppose that
for some $\eta>1$ the inclusion induces the zero map
\[
 H_j(U'_*(T_s))\longrightarrow H_j(U'_*(T_{\eta s}))
\]
for every $j\geq1$ and $0<s<R/\eta$. If $1\leq j\leq n$ and
$0<\eta^{n-j+1}r<R$, then the inclusion
$T_r\hookrightarrow T_{\eta^{n-j+1}r}$ induces the zero map on
both $H_j(E_*)$ and $H_j(Z_*)$.
\end{lemma}

\begin{proof}
Write $E_s=E_*(T_s)$, $Z_s=Z_*(T_s)$ and $U'_s=U'_*(T_s)$.
We argue by descending induction on $j$. The sequences in
\eqref{eq:cyclic-sequences} give the natural exact rows
\[
 \begin{aligned}
 H_{j+1}(Z_s)&\xrightarrow{\partial_1}H_j(E_s)\longrightarrow H_j(U'_s),\\
 H_{j+1}(E_s)&\xrightarrow{\partial_2}H_j(Z_s)\longrightarrow H_j(U'_s).
 \end{aligned}
\]
Take $s=\eta r$. The image of a class from $H_j(E_r)$ in $H_j(E_s)$
maps to zero in $H_j(U'_s)$, since the composite factors through the
zero map $H_j(U'_r)\to H_j(U'_s)$. It therefore comes from a class
in $H_{j+1}(Z_s)$. The second row gives the same conclusion with
$E$ and $Z$ interchanged.

For $j=n$ both groups on the left vanish, proving the initial step.
For $j<n$, the induction hypothesis in degree $j+1$ sends both lifts
to zero at radius
\[
 \eta^{n-(j+1)+1}s=\eta^{n-j}s=\eta^{n-j+1}r<R.
\]
Naturality of the connecting maps $\partial_1$ and $\partial_2$
gives the conclusion in degree $j$.
\end{proof}

\begin{proof}[Proof of Theorem~\ref{thm:homological-vanishing}]
Fix a compact set $K\Subset V$ and take $\Lambda$ and $s_0$ from
Lemma~\ref{lem:preimage}. Choose
\[
 C=\begin{cases}
 \Lambda,&m=2,\\
 \Lambda^n,&m>2,
 \end{cases}
 \qquad r_K=\frac{s_0}{C}.
\]
Let $a\in A\cap K$ and $0<r<r_K$. Applying Lemma~\ref{lem:preimage}
with $s=Cr/\Lambda<s_0$ gives $B(a,Cr)\Subset V$. For every
$0<s<s_0$, the inclusion $X_s\hookrightarrow X_{\Lambda s}$
factors through the ball in \eqref{eq:homology-full-preimage}
and hence induces zero on homology in positive degrees.

If $m=2$, naturality of \eqref{eq:double-transfer} gives
\eqref{eq:main-homology-vanishing} immediately. Suppose $m>2$.
By the first isomorphism in \eqref{eq:cyclic-ball-homology},
Lemma~\ref{lem:homology-descent} applies with $R=s_0$ and
$\eta=\Lambda$. For $0\leq i<n$, take $j=i+1$. The second
isomorphism in \eqref{eq:cyclic-ball-homology} gives vanishing at
radius $\Lambda^{n-i}r$. Since $\Lambda^{n-i}r\leq Cr$, the map
to radius $Cr$ factors through this zero map. For $i\geq n$,
$H_{i+1}(E_*(T_r))=0$ because the complex vanishes above degree $n$.
The choices of $C$ and $r_K$ are independent of $i$ and of the
prime divisor $\ell$ of $m$.
\end{proof}

\begin{corollary}\label{thm:turning}
Under the hypotheses of Theorem~\ref{thm:homological-vanishing},
there is a constant $C_1=C_1(n,m,K_O(p))$ such that for each
compact $K\Subset V$ there exists $s_K>0$ with the following
property. If $a\in A\cap K$, $b\in A$ and $0<|a-b|<s_K$, then
$a$ and $b$ can be joined by a path $\gamma$ satisfying
\[
 \gamma\subset A\cap B(a,C_1|a-b|),\qquad
 \diam\gamma\leq C_1|a-b|.
\]
\end{corollary}

\begin{proof}
Fix a prime $\ell\mid m$ and take $s_K=r_K/2$. Put
$r=2|a-b|$. Then $r<r_K$ and both points lie in $A\cap B(a,r)$. By
\eqref{eq:main-homology-vanishing} in degree zero, $[b]-[a]$
vanishes in $\widetilde H_0(A\cap B(a,2C|a-b|);\mathbb F_\ell)$.
Since singular $H_0$ over $\mathbb F_\ell$ has one basis element
for each path component, $a$ and $b$ lie in the same path component
of this set. A path joining them there has diameter at most
$4C|a-b|$. Thus $C_1=4C$ suffices.
\end{proof}

\section{Incompatible branch-value configurations}\label{sec:single-point-patches}

A subset $A$ of a metric space $(Y,d)$ has \emph{local bounded
turning at $o\in A$} if there are a neighborhood $N$ of $o$ and
a constant $C\geq1$ such that any $x,y\in A\cap N$ can be joined
by a path $\gamma$ in $A$ with
\[
 \diam_d\gamma\leq C d(x,y).
\]
If the same estimate holds for all $x,y\in A$ with one constant
$C$, we say that $A$ has \emph{bounded turning}.
We call $Y$ doubling with constant $D_0$ if every open ball in $Y$
can be covered by at most $D_0$ open balls of half its radius.
By Corollary~\ref{thm:turning}, two proper quasiregular surjections
with full winding models onto the same Euclidean domain have
branch-value sets with local bounded turning in the same metric.
We construct two locally flat $(n-2)$-dimensional submanifolds
$A_1,A_2$ whose common level sets occur in different orders.
No compatible metric that is doubling near $o$ can give both sets
local bounded turning at $o$.

\subsection{The order of the common level sets}
\label{subsec:single-point-levels}

Fix $n\geq3$, put $k=n-2$ and let $o$ be the origin. Set
\[
 V=B^n(0,1)\subset\C\times\R^k,\qquad
 P=\{0\}\times\R^k,\qquad A_1=P\cap V.
\]
Define $\tau_1:A_1\to[0,1)$ by $\tau_1(0,u)=|u|$. For $0<t<1$,
the level set
\[
 M(t)=\tau_1^{-1}(t)=\{(0,u):|u|=t\}
\]
is a $(k-1)$-sphere. When $n=3$, it consists of two points.
For $j\geq1$, put $N_j=j+2$ and choose radii $r_j$ satisfying
\begin{equation}\label{eq:single-point-scales}
 0<r_1<\frac18,\qquad 0<r_{j+1}<\frac{r_j}{4}.
\end{equation}
Set $b_j=r_j/(10N_j)$ and define
\[
 t_{j,i}=r_j+(i-N_j-1)b_j,\qquad 1\leq i\leq 2N_j+1.
\]
These radii are equally spaced in $[9r_j/10,11r_j/10]$. We shall
construct $A_2$ and a continuous function $\tau_2:A_2\to[0,1)$
such that each $M(t_{j,i})$ is a full level set of both $\tau_1$
and $\tau_2$, possibly at different values. The two rows below
list the labels of these sets in order of increasing $\tau_1$- and
$\tau_2$-values, respectively.
\begin{equation*}
\begin{aligned}
 \mathcal L_{1,j}
   &=(L,u_1,v_1,u_2,v_2,\ldots,u_{N_j-1},v_{N_j-1},u_{N_j},R),\\
 \mathcal L_{2,j}
   &=(u_1,u_2,\ldots,u_{N_j},L,R,v_1,\ldots,v_{N_j-1}).
\end{aligned}
\end{equation*}
For fixed $j$, regard each row as a bijection from the positions
$\{1,\ldots,2N_j+1\}$ to the labels. The set with label $\lambda$
is
\[
 M_{j,\lambda}=M\bigl(t_{j,\mathcal L_{1,j}^{-1}(\lambda)}\bigr).
\]
The same label denotes the same subset of $V$ in both rows.

\begin{table}[htbp]
 \centering
 \caption{Order of the common level sets when $N_j=4$.}
 \label{tab:single-point-orders}
 \smallskip
 \renewcommand{\arraystretch}{1.13}
 \setlength{\tabcolsep}{8.4pt}
 \begin{tabular}{@{}c*{9}{c}@{}}
 \toprule
 Position & $1$ & $2$ & $3$ & $4$ & $5$ & $6$ & $7$ & $8$ & $9$ \\
 \midrule
 {\color{Qone}$\mathcal L_{1,j}$} & $L$ & $u_1$ & $v_1$ & $u_2$ & $v_2$ & $u_3$ & $v_3$ & $u_4$ & $R$ \\
 {\color{Qtwo}$\mathcal L_{2,j}$} & $u_1$ & $u_2$ & $u_3$ & $u_4$ & $L$ & $R$ & $v_1$ & $v_2$ & $v_3$ \\
 \bottomrule
 \end{tabular}
\end{table}

Table~\ref{tab:single-point-orders} illustrates the two relations
used below. For $1\leq i<\ell\leq N_j$, $v_i$ lies between $u_i$
and $u_\ell$ in the first row, while $L$ and $R$ both lie between
$u_i$ and $v_i$ in the second.

To realize the second row, we must send position $i$ to the
position of $\mathcal L_{2,j}(i)$ in the first row. Thus we set
\[
 \sigma_j=\mathcal L_{1,j}^{-1}\circ\mathcal L_{2,j},\qquad
 D_j=B^3\bigl((0,r_j),r_j/5\bigr)\subset\C\times\R.
\]
We construct an orientation-preserving bilipschitz homeomorphism
$\phi_j:\C\times\R\to\C\times\R$ supported in $D_j$ such that
\begin{equation}\label{eq:single-point-permutation}
 \phi_j(0,t_{j,i})=(0,t_{j,\sigma_j(i)}).
\end{equation}
Let $c$ be the midpoint of two adjacent marked points, and let
$R_\theta$ denote rotation through angle $\theta$ about the real
axis of $\C\times\{0\}$. Define
\[
 T(x)=c+R_{\alpha(|x-c|)}(x-c),\qquad
 \alpha(s)=
 \begin{cases}
  \pi,&0\leq s\leq b_j/2,\\
  \pi(3-4s/b_j),&b_j/2<s<3b_j/4,\\
  0,&s\geq3b_j/4.
 \end{cases}
\]
This interchanges the chosen points at distance $b_j/2$ from $c$
and fixes all other marked points in the group, which are at least
$3b_j/2$ away. The support lies in $D_j$ since
\[
 |c-(0,r_j)|+\frac{3b_j}{4}
 \leq\frac{r_j}{10}+\frac{3r_j}{40N_j}<\frac{r_j}{5}.
\]
The map preserves distance from $c$, so replacing $\alpha$ by
$-\alpha$ gives its inverse. Replacing $\alpha$ by $\lambda\alpha$,
$0\leq\lambda\leq1$, gives an isotopy from the identity to $T$.

If $s=|x-c|\leq t=|y-c|$, rotating both vectors first through
$\alpha(t)$ gives
\[
 |T(x)-T(y)|\leq |x-y|+s|\alpha(s)-\alpha(t)|
 \leq(1+3\pi)|x-y|.
\]
Indeed, if the angles differ, then $s<3b_j/4$, and
$\Lip(\alpha)=4\pi/b_j$. The same estimate holds for $T^{-1}$.
Every permutation of $2N_j+1$ positions is a product of at most
$\binom{2N_j+1}{2}=N_j(2N_j+1)$ adjacent transpositions.
Composing the corresponding maps gives $\phi_j$ satisfying
\eqref{eq:single-point-permutation}.

Since $\phi_j$ fixes the complement of $D_j$ pointwise, it maps
$D_j$ onto itself. In particular, if $t>0$ and
$\phi_j(z,t)=(z',t')$, then $t'>0$. Define $\Psi_j$ on
$\C\times\R^k$ by
\[
 \Psi_j(z,t\omega)=(z',t'\omega)
 \quad(t>0,\ \omega\in\mathbb S^{k-1}),\qquad
 \Psi_j(z,0)=(z,0).
\]
The same construction with $\phi_j^{-1}$ gives the inverse.
Since $|(z,t\omega)|=|(z,t)|$, the support of $\Psi_j$ lies in
\begin{equation}\label{eq:single-point-support}
 \left\{X:\frac{4r_j}{5}<|X|<\frac{6r_j}{5}\right\}.
\end{equation}
If $(z,t)$ is moved, both $t$ and $t'$ lie in $(4r_j/5,6r_j/5)$.
Hence $2/3\leq t'/t\leq3/2$ for every $t>0$.

For $X=(z,t\omega)$ and $Y=(w,s\eta)$, the identity
\begin{equation}\label{eq:polar-distance-identity}
 |t\omega-s\eta|^2=(t-s)^2+ts|\omega-\eta|^2
\end{equation}
gives, with $\phi_j(w,s)=(w',s')$,
\begin{align*}
 |\Psi_j(X)-\Psi_j(Y)|^2
 &= |z'-w'|^2+(t'-s')^2+t's'|\omega-\eta|^2\\
 &\leq \Lip(\phi_j)^2\bigl(|z-w|^2+(t-s)^2\bigr)
       +\tfrac94 ts|\omega-\eta|^2\\
 &\leq \max\{\Lip(\phi_j)^2,9/4\}\,|X-Y|^2.
\end{align*}
By continuity the estimate also holds when $t=0$ or $s=0$.
Applying the same argument to the inverse gives
\begin{equation}\label{eq:scale-independent-bilipschitz}
 \max\{\Lip(\Psi_j),\Lip(\Psi_j^{-1})\}
 \leq L_j,\qquad L_j=(1+3\pi)^{N_j(2N_j+1)}.
\end{equation}
The bound $L_j$ depends only on $N_j$. This allows us to choose
the radii $r_j$ later in Section~\ref{subsec:regular-refinement}
to control the distortion integral.

The lifted isotopies show that each $\Psi_j$ preserves orientation.
By \eqref{eq:single-point-scales}, the annuli in
\eqref{eq:single-point-support} are disjoint and accumulate only
at $o$. Set $\Psi=\Psi_j$ on the $j$th annulus and $\Psi=\mathrm{id}$
elsewhere. Each $\Psi_j$ maps its annulus onto itself and fixes
a neighborhood of its boundary. On this annulus $\Psi$ and $\Psi^{-1}$
move points by at most $12r_j/5$, proving continuity at $o$.
Extending $\Psi$ by $\Psi(\infty)=\infty$ gives an
orientation-preserving homeomorphism of $\Sn$.

Put
\[
 A_2=\Psi(A_1),\qquad
 \tau_2=\tau_1\circ\Psi^{-1}:A_2\longrightarrow[0,1).
\]
As the image of $A_1$ under an ambient homeomorphism, $A_2$ is
locally flat, including at $o$.
By construction, $\tau_1^{-1}(t_{j,i})=M_{j,\mathcal L_{1,j}(i)}$.
Since $\Psi_j$ preserves $\omega$, \eqref{eq:single-point-permutation}
gives
\begin{equation}\label{eq:common-full-levels}
 \tau_2^{-1}(t_{j,i})
 =\Psi\bigl(M(t_{j,i})\bigr)
 =M(t_{j,\sigma_j(i)})
 =M_{j,\mathcal L_{2,j}(i)}.
\end{equation}
Thus for $\nu=1,2$, a path in $A_\nu$ whose endpoint values under
$\tau_\nu$ lie on opposite sides of $t_{j,i}$ must meet
$M_{j,\mathcal L_{\nu,j}(i)}$ by the intermediate value theorem.
All the marked levels of the $j$th group lie in $B(o,6r_j/5)$.

\Needspace{11\baselineskip}
\subsection{A packing estimate in doubling spaces}
\label{subsec:doubling-packing}

\begin{proposition}\label{prop:doubling-obstruction}
Let $V'\subseteq V$ be an open neighborhood of $o$ and let $d_Y$
be a metric on $V'$ inducing its original topology. Suppose some
neighborhood $W\subseteq V'$ of $o$ is doubling in the induced
metric. Then $A_1\cap V'$ and $A_2\cap V'$ cannot both have local
bounded turning at $o$ with respect to $d_Y$.
In particular, for every homeomorphism $h:V'\to h(V')\subset\Sn$,
at least one of $h(A_1\cap V')$ and $h(A_2\cap V')$ fails to have
local bounded turning at $h(o)$ in the chordal metric.
\end{proposition}

\begin{proof}
Write $A_\nu'=A_\nu\cap V'$ for $\nu=1,2$, and let $D_0$ be a
doubling constant for $W$. Suppose both sets have local bounded
turning at $o$. Choose a common neighborhood $N\subseteq W$ of
$o$ such that any $x,y\in A_\nu'\cap N$ can be joined in $A_\nu'$
by a path of diameter at most $C_\nu d_Y(x,y)$, where $C_\nu\geq1$.

Since $r_j\to0$ and $d_Y$ induces the original topology, all
sufficiently large $j$ satisfy
\[
 \bigcup_\lambda M_{j,\lambda}\subset B(o,6r_j/5)\subset N.
\]
Fix such a $j$. All marked levels of this group lie in
$A_1'\cap A_2'\cap N$, and the intermediate value argument still
applies to paths in $A_\nu'$.

By compactness and disjointness, there are $a_j\in M_{j,L}$ and
$a_j'\in M_{j,R}$ with
\[
 d_Y(a_j,a_j')=\dist_{d_Y}(M_{j,L},M_{j,R})=:\delta_j>0.
\]
Join $a_j$ to $a_j'$ in $A_1'$ by a path of diameter at most
$C_1\delta_j$. By the first row it meets every $M_{j,u_i}$.
Choosing one intersection point $z_i$ on each gives
\begin{equation}\label{eq:doubling-packing-ball}
 d_Y(a_j,z_i)\leq C_1\delta_j,\qquad 1\leq i\leq N_j.
\end{equation}

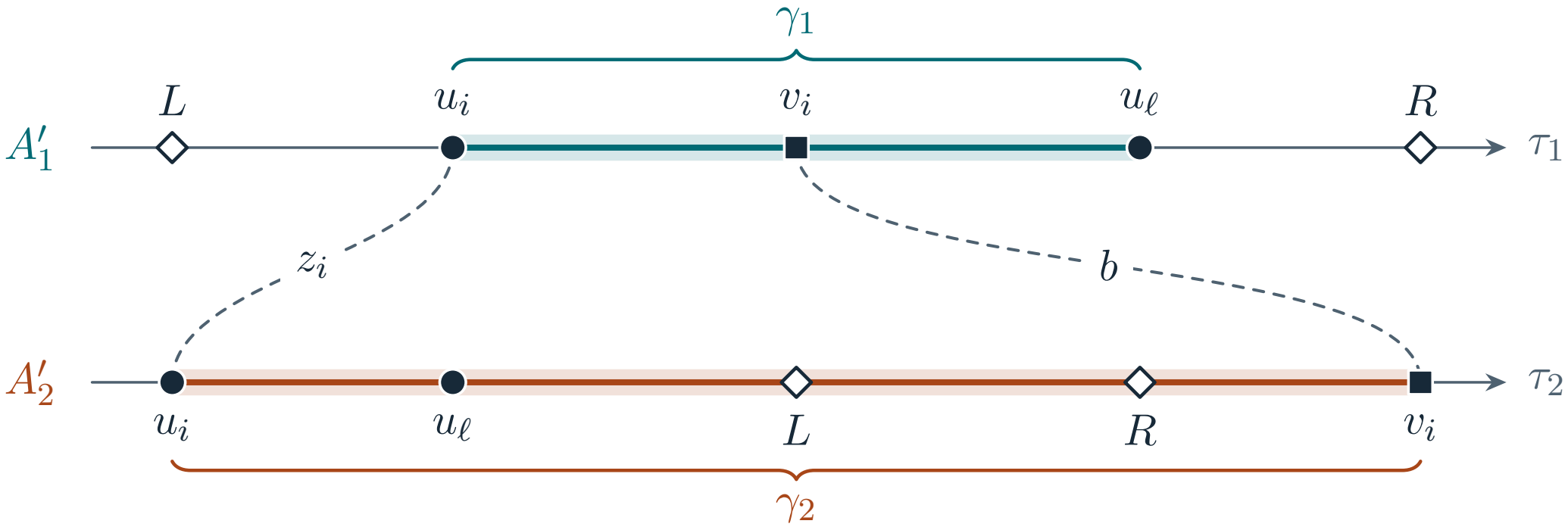
\begin{figure}[htbp]
  \centering
  \begin{tikzpicture}[x=1cm,y=1cm,font=\normalsize,text=Qink,
      line cap=round,line join=round,
      axis/.style={Qrule,line width=.65pt,-{Stealth[length=5.2pt,width=4.4pt]}},
      transfer/.style={draw=Qrule,line width=.75pt,dash pattern=on 2.55pt off 2.6pt},
      interval/.style={line width=1.5pt,draw=#1,preaction={draw=#1!16,line width=6.5pt}},
      endpoint/.style={fill=white,draw=Qink,line width=.86pt},
      crossing/.style={fill=Qink,draw=white,line width=.67pt}]
    % The horizontal coordinates encode order, not distance.
    \draw[axis] (-.70,0) -- (11.65,0) node[right=1.3pt] {$\tau_1$};
    \draw[axis] (-.70,-2.05) -- (11.65,-2.05) node[right=1.3pt] {$\tau_2$};
    \node[left=5pt,text=Qone] at (-.70,0) {$A'_1$};
    \node[left=5pt,text=Qtwo] at (-.70,-2.05) {$A'_2$};
    \draw[transfer] (2.45,0) .. controls (2.45,-.94) and (0,-1.11) .. (0,-2.05)
       node[pos=.5,fill=white,inner xsep=3.7pt,inner ysep=2.1pt] {$z_i$};
    \draw[transfer] (5.45,0) .. controls (5.45,-1.21) and (10.90,-.84) .. (10.90,-2.05)
       node[pos=.5,fill=white,inner xsep=3.7pt,inner ysep=2.1pt] {$b$};
    \draw[interval=Qone] (2.45,0) -- (8.45,0);
    \draw[interval=Qtwo] (0,-2.05) -- (10.90,-2.05);
    \foreach \x/\lab in {0/L,2.45/u_i,5.45/v_i,8.45/u_\ell,10.9/R}
      \node[above=4.2pt] at (\x,0) {$\lab$};
    \foreach \x/\lab in {0/u_i,2.45/u_\ell,5.45/L,8.45/R,10.9/v_i}
      \node[below=4.2pt] at (\x,-2.05) {$\lab$};
    \foreach \x/\y in {0/0,10.9/0,5.45/-2.05,8.45/-2.05}{
      \begin{scope}[shift={(\x,\y)}]
        \path[endpoint] (0,3.7pt)--(3.7pt,0)--(0,-3.7pt)--(-3.7pt,0)--cycle;
      \end{scope}}
    \foreach \x/\y in {2.45/0,8.45/0,0/-2.05,2.45/-2.05}
      \path[crossing] (\x,\y) circle[radius=3.25pt];
    \foreach \x/\y in {5.45/0,10.9/-2.05}
      \path[crossing] (\x,\y) ++(-3.0pt,-3.0pt) rectangle ++(6.0pt,6.0pt);
    \draw[Qone,line width=.85pt,decorate,decoration={brace,amplitude=4.5pt}]
      (2.45,.69) -- (8.45,.69) node[midway,above=4.2pt,text=Qone] {$\gamma_1$};
    \draw[Qtwo,line width=.85pt,decorate,decoration={brace,amplitude=4.5pt,mirror}]
      (0,-2.74) -- (10.9,-2.74) node[midway,below=4.2pt,text=Qtwo] {$\gamma_2$};
  \end{tikzpicture}
\caption{Relative order of five common levels for $i<\ell$.
The horizontal spacing is schematic. Dashed curves match the same
points $z_i$ and $b$ across the two rows. The braces indicate the
intervals that must be covered by $\tau_1\circ\gamma_1$ and
$\tau_2\circ\gamma_2$, respectively.}
  \label{fig:crossing-levels}
\end{figure}

Fix $i<\ell$. Join $z_i$ to $z_\ell$ in $A_1'$ by a path
$\gamma_1$ with $\diam_{d_Y}\gamma_1\leq C_1d_Y(z_i,z_\ell)$.
Since $v_i$ lies between $u_i$ and $u_\ell$ in the first row,
$\gamma_1$ meets $M_{j,v_i}$ at some point $b$.
Both $z_i$ and $b$ lie on common marked levels, so they belong to
$A_2'\cap N$. Join them in $A_2'$ by a path $\gamma_2$ of diameter
at most $C_2d_Y(z_i,b)$. In the second row, $L$ and $R$ both lie
between $u_i$ and $v_i$. By \eqref{eq:common-full-levels},
$\gamma_2$ meets both $M_{j,L}$ and $M_{j,R}$, as illustrated in
Figure~\ref{fig:crossing-levels}. Consequently,
\begin{equation}\label{eq:packing-separation}
 \delta_j\leq\diam_{d_Y}\gamma_2
 \leq C_2d_Y(z_i,b)
 \leq C_2\diam_{d_Y}\gamma_1
 \leq C_1C_2d_Y(z_i,z_\ell).
\end{equation}
By \eqref{eq:doubling-packing-ball}, all $z_i$ lie in the ball
$W\cap B_{d_Y}(a_j,2C_1\delta_j)$ of the subspace $W$. Put
$q=\lceil\log_2(4C_1^2C_2)\rceil$. Iterating the doubling condition
$q$ times covers this ball by at most $D_0^q$ open balls in $W$ of
radius $2C_1\delta_j/2^q$. Two points in any one of them have distance
strictly less than $4C_1\delta_j/2^q\leq\delta_j/(C_1C_2)$.
By \eqref{eq:packing-separation}, each contains at most one $z_i$.
Thus $N_j\leq D_0^q$ independently of $j$, contradicting
$N_j\to\infty$.

For the last assertion, pull back the chordal metric by $h$.
This gives a compatible doubling metric on $V'$, since every
subset of the Euclidean sphere is doubling in the induced metric.
The first assertion now applies.
\end{proof}
\begin{remark}
Fix $j$ and suppose both turning estimates hold for pairs of
points on the marked levels in a common Euclidean chart.
Retain the notation above for their images in $\R^n$.
By \eqref{eq:doubling-packing-ball} and \eqref{eq:packing-separation},
the open balls centered at the $z_i$ with radius
$\rho=\delta_j/(2C_1C_2)$ are pairwise disjoint and lie in
$B(a_j,C_1\delta_j+\rho)$. Comparing volumes gives
\[
 N_j\rho^n\leq(C_1\delta_j+\rho)^n,\qquad
 N_j\leq(1+2C_1^2C_2)^n.
\]
In particular,
\[
 \max\{C_1,C_2\}\geq
 \left(\frac{N_j^{1/n}-1}{2}\right)^{1/3}.
\]
\end{remark}

\subsection{Two preimages of a branch value}\label{subsec:common-domain}

\begin{corollary}\label{cor:common-domain}
Let $f:X\to Y$ be a branched cover between domains in $\Sn$.
Let $U_1,U_2\subset X$ be disjoint domains and let $T\subseteq Y$
be a proper subdomain of $\Sn$. Suppose that, for $i=1,2$, the
restriction $p_i=f|_{U_i}:U_i\to T$ is a proper surjection with
a full winding model of order $m_i\geq2$. Suppose also that a
homeomorphism $b:V\to T$ satisfies
\[
 p_i(B_{p_i})=b(A_i),\qquad i=1,2.
\]
Then $b(o)$ has a unique preimage $x_i$ in each $U_i$. For every
domain $U\subseteq X$ containing both $x_1$ and $x_2$, the
restriction $f|_U:U\to f(U)$ has no quasiregular representative.
\end{corollary}

\begin{proof}
As $o\in A_1\cap A_2$, the full winding models give
$p_i^{-1}(b(o))=\{x_i\}$. Fix a domain $U\subseteq X$ containing
both points. By properness, each $p_i(U_i\setminus U)$ is relatively
closed in $T$ and omits $b(o)$. Choose $V'=B(o,\varepsilon)\Subset V$
so small that
\[
 T'=b(V')\subset T\setminus\bigcup_{i=1}^2p_i(U_i\setminus U).
\]
Then $U_i'=p_i^{-1}(T')\subset U$ for $i=1,2$, and $T'\subset f(U)$.
On every component of $U_i'$ the restriction of $p_i$ is open and
proper as a map into $T'$. Its image is therefore all of $T'$.
Every component contains $x_i$, so $U_i'$ is connected.

Write $\beta_i\circ p_i=W_{m_i}\circ\alpha_i$. Since $U_i'$ is
the full preimage of $T'$ under $p_i$,
\[
 \alpha_i(U_i')=W_{m_i}^{-1}(\beta_i(T')),\qquad
 p_i(B_{p_i}\cap U_i')=b(A_i\cap V').
\]
Thus both restrictions retain their full winding models.

Suppose that $q=h\circ(f|_U)\circ g:D\to E$ is quasiregular for
homeomorphisms $g:D\to U$ and $h:f(U)\to E$. The disjoint domains
$g^{-1}(U_i')$ admit separate orientation-preserving stereographic
charts $\sigma_i$. Since $h(T')$ is homeomorphic to an open ball,
it is a proper subset of $\Sn$. Choose one orientation-preserving
stereographic chart $\tau$ on $h(T')$ for both restrictions and
put $\zeta=\tau\circ h\circ b|_{V'}$. The maps
\[
 q_i=\tau\circ q\circ\sigma_i^{-1}:
 \sigma_i(g^{-1}(U_i'))\longrightarrow\zeta(V')
\]
are proper quasiregular surjections with full winding models
\[
 (\beta_i\circ h^{-1}\circ\tau^{-1})\circ q_i
 =W_{m_i}\circ(\alpha_i\circ g\circ\sigma_i^{-1}).
\]
Their branch-value sets are $q_i(B_{q_i})=\zeta(A_i\cap V')$.

Apply Corollary~\ref{thm:turning} to both maps with the same
compact neighborhood of $\zeta(o)$ in $\zeta(V')$. In a smaller
ball of diameter below both distance thresholds, the two turning
estimates hold simultaneously. Thus both $A_i\cap V'$ have local
bounded turning at $o$ in the compatible doubling metric
$d_Y(x,y)=|\zeta(x)-\zeta(y)|$, contrary to
Proposition~\ref{prop:doubling-obstruction}.
\end{proof}

\section{Sphere covers and analytic regularity}\label{sec:prescribed-degree}

We first construct a quasiregular cover of degree $d$ by joining
$d$ copies of $\Sn$ with $d-1$ branched double covers of balls.
The first and third blocks cover the same target ball. In the
third block we combine radial compression with the permutation of
Section~\ref{sec:single-point-patches} to prove
Theorem~\ref{thm:main-existence}. We then pass to Euclidean
coordinates to obtain the subdomain counterexample.

\subsection{A branched double cover of a ball}
\label{subsec:winding-bridge}

Write $W=W_2$ on $\Sn=\R^n\cup\{\infty\}$. A \emph{bilipschitz
ball} is a metric space bilipschitz homeomorphic to the closed
Euclidean unit ball. We equip each piece with its intrinsic length
metric $d_\nu$. For a bilipschitz ball this metric is bilipschitz
equivalent to the given one, as is seen by lifting line segments
in the unit ball.

For pieces glued along their boundaries, we use the chain
pseudometric
\[
 d(x,y)=\inf\sum_{a=1}^s d_{\nu_a}(x_{a-1},x_a),
 \qquad x_0=x,\quad x_s=y,
\]
where the infimum runs over finite chains with $x_{a-1},x_a$ in
a common piece $\nu_a$. A map agreeing on the seams and
$L$-Lipschitz on each piece is $L$-Lipschitz for this distance.
In each gluing below, a Lipschitz bijection onto a bilipschitz ball
or a sphere will show that $d$ separates points.

\begin{lemma}\label{lem:winding-bridge}
Let $D\subset\Sn$ be a closed round ball. There exist a compact
oriented $n$-manifold $M$ with two boundary components and a
continuous map $p_D:M\to D$ whose restriction to the interior is
a proper branched cover of $\operatorname{int}D$ of degree two.
The map $p_D$ takes each boundary component bilipschitzly onto
$\partial D$ and is a local homeomorphism near $\partial M$.
Its branch set is an embedded $(n-2)$-sphere in $\operatorname{int}M$,
with local model $W_2$ at every branch point. Attaching a
bilipschitz ball to either boundary component by any bilipschitz
homeomorphism yields a bilipschitz ball.
\end{lemma}

\begin{proof}
Let $C=\overline B^n((2,0),1/4)\subset\C\times\R^{n-2}$.
Since $\operatorname{Re}z>0$ on $C$, the inverse branches of $W$
given by halving the argument of $z$ and by adding $\pi$ to
this half-angle are smooth near $C$. Denote their images of $C$
by $C_+$ and $C_-$, respectively. Then
\[
 W^{-1}(C)=C_+\sqcup C_-,
\]
and each $W:C_\pm\to C$ is bilipschitz. Choose an
orientation-preserving M\"obius transformation $b_D$ taking
$\Sn\setminus\operatorname{int}C$ onto $D$, and set
\begin{equation}\label{eq:winding-bridge}
 M=\Sn\setminus
 \bigl(\operatorname{int}C_+\cup\operatorname{int}C_-\bigr),
 \qquad p_D=b_D\circ W|_M.
\end{equation}
Since $W$ fixes $P^*$ pointwise and $P^*\cap C=\varnothing$,
the branch sphere $P^*$ lies in $\operatorname{int}M$.
The map $p_D$ has degree two and $p_D^{-1}(\partial D)=\partial M$.
Near each boundary component it is locally bilipschitz and carries
the interior side of $M$ to the interior side of $D$.

To see that $C_\pm$ and $\Sn\setminus\operatorname{int}C_\pm$
are bilipschitz balls, let $\varphi:\R\to\R$ satisfy
$\varphi(\theta+2\pi)=\varphi(\theta)+2\pi$. On $[-\pi,\pi]$
take $\varphi$ odd, equal to $\theta/2$ for $|\theta|\leq\pi/2$
and affine from $(\pi/2,\pi/4)$ to $(\pi,\pi)$. Its slopes are
$1/2$ and $3/2$, so it induces a bilipschitz circle homeomorphism.
By the polar distance identity \eqref{eq:polar-distance-identity},
the map
\[
 (re^{i\theta},u)\longmapsto(re^{i\varphi(\theta)},u)
\]
is bilipschitz and maps $C$ onto $C_+$. Postcomposition with a
rotation by $\pi$ in the first factor gives $C_-$ instead.
Both maps preserve the Euclidean norm, so the formula for chordal
distance gives bilipschitz extensions to $\Sn$. The conclusion
follows since $C$ and $\Sn\setminus\operatorname{int}C$ are round
balls and the chordal and round metrics are bilipschitz equivalent.

Every bilipschitz homeomorphism $h$ of $\mathbb S^{n-1}$ extends
bilipschitzly to the closed unit ball by $r\omega\mapsto rh(\omega)$,
again by \eqref{eq:polar-distance-identity}. In ball coordinates
this extends any prescribed bilipschitz identification of the
boundary of the attached ball with $\partial C_+$. Map the attached
ball onto $C_+$ by this extension and use the identity on $M$.
The resulting bijection onto
$\Sn\setminus\operatorname{int}C_-$ is Lipschitz by the chain
description of the distance.

For the inverse, flatten the smooth seam $\partial C_+$ in a
bilipschitz coordinate ball. A straight segment in this chart
splits into at most two segments, each in one closed half-ball.
The bounds on the two pieces therefore give a local Lipschitz
bound for the inverse across the seam. Away from the seam the
bound follows from the corresponding piece. A finite cover and
subdivision of paths give a global bound for the intrinsic length
metric of the target. This argument also applies when gluing
along a round sphere below. Interchanging $+$ and $-$ proves the
other filling assertion.
\end{proof}

\subsection{The construction in degree \texorpdfstring{$d$}{d}}
\label{subsec:degree-d-chain}

Let $V=B^n(0,1)$ and $A_1=P\cap V$. For each sequence of radii
satisfying \eqref{eq:single-point-scales}, let $A_2=\Psi(A_1)$
be as in Section~\ref{subsec:single-point-levels}. The initial
cover and the coordinate charts in the next proposition can be
chosen independently of the radii.

\begin{proposition}\label{prop:degree-d-construction}
Let $n\geq3$ and $d\geq4$ be integers. There exist a Lipschitz
quasiregular cover $F_0:\Sn\to\Sn$ of degree $d$ with
$J_{F_0}>0$ almost everywhere, a closed round ball $D\subset\Sn$
and two orientation-preserving bilipschitz charts
$\theta_1,\theta_3:V\to\Sn$ with disjoint images such that
\begin{equation}\label{eq:base-cover-local-model}
 F_0\circ\theta_1=F_0\circ\theta_3=b_D\circ W_2,
\end{equation}
where $b_D$ is as in \eqref{eq:winding-bridge}.
For any homeomorphism $H:V\to V$ equal to the identity near
$\partial V$, define $F:\Sn\to\Sn$ by
\begin{equation}\label{eq:degree-d-two-restrictions}
 F\circ\theta_3=b_D\circ H\circ W_2,\qquad
 F|_{\Sn\setminus\theta_3(V)}
 =F_0|_{\Sn\setminus\theta_3(V)}.
\end{equation}
\Needspace{4\baselineskip}
Then the following hold.
\begin{enumerate}
\item $F$ is a branched cover of degree $d$ with the same
branch set and local indices as $F_0$.

\item If $H(A_1)=A_2$, then $F$ satisfies
Theorem~\ref{thm:main-existence}\textup{(i)}, and $b_D(o)$
has a unique preimage $x_i$ in each $\theta_i(V)$, $i=1,3$.
The restriction of $F$ to any domain containing both $x_1$
and $x_3$ has no quasiregular representative.
\end{enumerate}
\end{proposition}

\begin{proof}
Take $d$ copies of the target sphere, one for each vertex of a
chain. Assign a closed round ball $D_i$ to the edge joining $i$
to $i+1$, with $D_1=D_3=D$. Choose the remaining balls pairwise
disjoint and disjoint from $D$. Let $Q_i$ be the $i$th sphere
with the interiors of the incident balls removed. These balls are
disjoint at each vertex because edges $1$ and $3$ have no common
vertex.

For each edge $i$, attach a copy $M_i$ of the block from
Lemma~\ref{lem:winding-bridge} to $Q_i$ and $Q_{i+1}$ using the
two boundary maps of $p_{D_i}$. Use the same $b_D$ on $M_1$ and
$M_3$. Denote the resulting space by $X$.
Figure~\ref{fig:four-sheets} illustrates the case $d=4$.

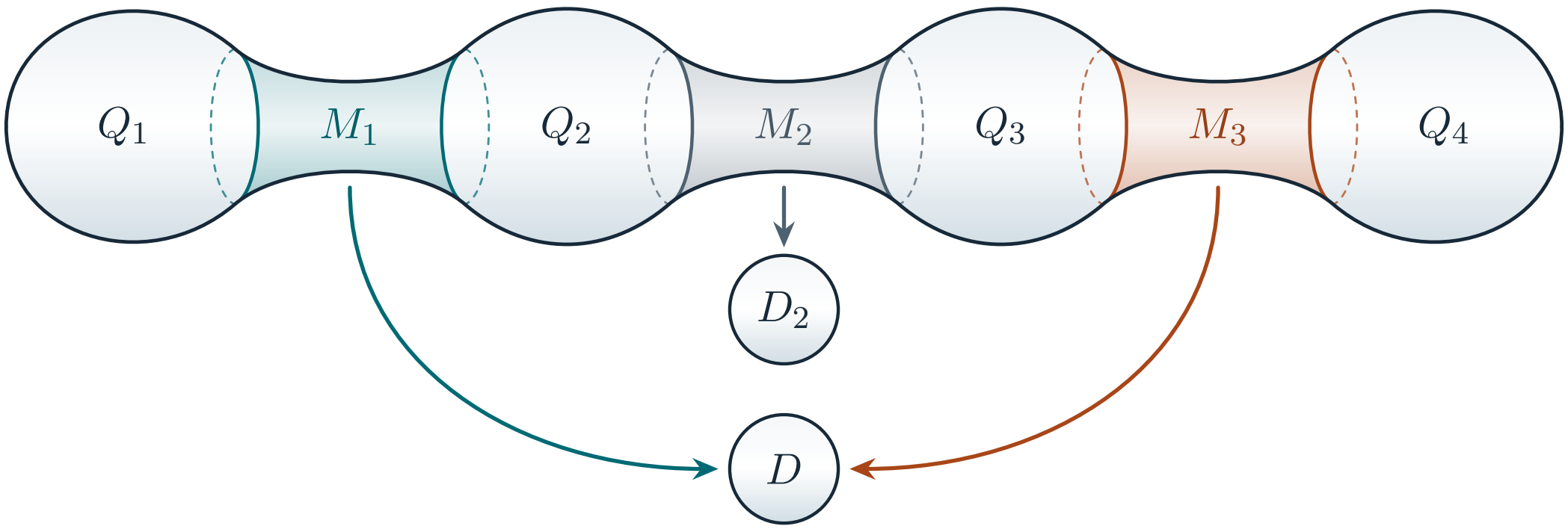
\begin{figure}[htbp]
  \centering
  \begin{tikzpicture}[x=1cm,y=1cm,font=\normalsize,text=Qink,line join=round,line cap=round,
     doublemap/.style={line width=1pt,-{Stealth[length=6.5pt,width=5.4pt]}},
     seam/.style={line width=.85pt},
     hidden/.style={line width=.53pt,dash pattern=on 1.55pt off 1.9pt}]
    % Meridional schematic of the four punctured spheres and three bridges.
    \def\topprofile{(-6.88,0)
      .. controls (-6.88,.96) and (-5.65,1.36) .. (-4.86,.69)
      .. controls (-4.41,.30) and (-3.27,.30) .. (-2.82,.69)
      .. controls (-2.27,1.16) and (-1.57,1.16) .. (-1.02,.69)
      .. controls (-.57,.30) and (.57,.30) .. (1.02,.69)
      .. controls (1.57,1.16) and (2.27,1.16) .. (2.82,.69)
      .. controls (3.27,.30) and (4.41,.30) .. (4.86,.69)
      .. controls (5.65,1.36) and (6.88,.96) .. (6.88,0)}
    \def\bottomprofile{(6.88,0)
      .. controls (6.88,-.96) and (5.65,-1.36) .. (4.86,-.69)
      .. controls (4.41,-.30) and (3.27,-.30) .. (2.82,-.69)
      .. controls (2.27,-1.16) and (1.57,-1.16) .. (1.02,-.69)
      .. controls (.57,-.30) and (-.57,-.30) .. (-1.02,-.69)
      .. controls (-1.57,-1.16) and (-2.27,-1.16) .. (-2.82,-.69)
      .. controls (-3.27,-.30) and (-4.41,-.30) .. (-4.86,-.69)
      .. controls (-5.65,-1.36) and (-6.88,-.96) .. (-6.88,0)}
    \begin{scope}
      \clip \topprofile -- \bottomprofile --cycle;
      \shade[bottom color=Qfog,top color=Qfog!44,middle color=white]
        (-7,-1.08) rectangle (7,1.08);
      \foreach \x/\c in {-3.84/Qone,0/Qrule,3.84/Qtwo}{
        \begin{scope}[shift={(\x,0)}]
         \shade[bottom color=\c!37,top color=\c!26,middle color=\c!7]
           (-1.02,.69) .. controls (-.74,.55) and (-.74,-.55) .. (-1.02,-.69)
           -- (1.02,-.69) .. controls (.74,-.55) and (.74,.55) .. (1.02,.69)
           --cycle;
         \foreach \s in {-1,1}{
           \draw[hidden,\c!75] (\s*1.02,.69) .. controls (\s*1.30,.55) and (\s*1.30,-.55) .. (\s*1.02,-.69);
           \draw[seam,\c] (\s*1.02,.69) .. controls (\s*.74,.55) and (\s*.74,-.55) .. (\s*1.02,-.69);
         }
        \end{scope}}
    \end{scope}
    \draw[line width=.90pt,Qink] \topprofile;
    \draw[line width=.90pt,Qink] \bottomprofile;
    \foreach \i/\x in {1/-5.84,2/-1.92,3/1.92,4/5.84}
      \node at (\x,0) {$Q_{\i}$};
    \foreach \i/\x/\c in {1/-3.84/Qone,2/0/Qrule,3/3.84/Qtwo}
      \node[text=\c!90!black] at (\x,0) {$M_{\i}$};
    % The two nonadjacent blocks map to the same ball D.
    \draw[doublemap,Qone] (-3.84,-.54) .. controls (-3.84,-2.10) and (-2.36,-3.03) .. (-.58,-3.03);
    \draw[doublemap,Qtwo] (3.84,-.54) .. controls (3.84,-2.10) and (2.36,-3.03) .. (.58,-3.03);
    \draw[doublemap,Qrule] (0,-.54) -- (0,-1.07);
    \foreach \cy/\lab in {-1.62/D_2,-3.03/D}{
      \begin{scope}[shift={(0,\cy)}]
        \shade[bottom color=Qfog,top color=Qfog!25,middle color=white]
          (0,0) circle[radius=.48];
        \draw[Qink,line width=.82pt] (0,0) circle[radius=.48];
        \node at (0,0) {$\lab$};
      \end{scope}}
  \end{tikzpicture}
  \caption{Gluing in degree four. Each $M_i$ joins $Q_i$ to $Q_{i+1}$.
  Both $M_1$ and $M_3$ cover $D$, while $M_2$ covers a disjoint
  ball $D_2$. In the construction of Theorem~\ref{thm:main-existence},
  the map is subsequently modified only in $M_3$.}
  \label{fig:four-sheets}
\end{figure}

Let $Z_i$ denote the partial union ending at $Q_i$, with its own
glued distance. We have $Z_1=Q_1$, a round ball. If $Z_i$ is a
bilipschitz ball, then so is $Z_i\cup M_i$ by
Lemma~\ref{lem:winding-bridge}. Identify this ball with $D_i$ by
extending the prescribed boundary map radially in ball coordinates.
Together with the identity on $Q_{i+1}$, this gives a bilipschitz
homeomorphism from $Z_{i+1}$ onto
$\Sn\setminus\operatorname{int}D_{i+1}$ for $i+1<d$, by the
seam comparison in the lemma. This identification is the identity
on the remaining boundary of $Q_{i+1}$, so the next attaching map
is bilipschitz. At the last vertex there is no remaining hole,
and $Z_d=X$ is bilipschitz homeomorphic to $\Sn$.

Define $\mathcal F_0:X\to\Sn$ by the natural inclusion on each
$Q_i$ and by $p_{D_i}$ on each $M_i$. Along a seam the two maps
agree and carry half-neighborhoods homeomorphically to opposite
sides of $\partial D_i$. Thus $\mathcal F_0$ is a local
homeomorphism there. The induced boundary orientations are
opposite, so the orientations of the pieces define an orientation
of $X$. Choose an orientation-preserving bilipschitz homeomorphism
$\rho:\Sn\to X$.

Write $P_i^*$ for the copy of $P^*$ in $M_i$. The local model along
$P_i^*$ is $W_2$, and there is no other branching. A point outside
$\bigcup_{i=1}^{d-1}D_i$ has one preimage in each $Q_i$ and none
in the blocks. Hence $\mathcal F_0$ is a sense-preserving branched
cover with
\[
 \deg\mathcal F_0=d,\qquad
 B_{\mathcal F_0}=\bigsqcup_{i=1}^{d-1}P_i^*.
\]
Put $F_0=\mathcal F_0\circ\rho$. Away from $P^*$ the singular values
of $W_2$ are $2,1,\ldots,1$ in the round metric, since $W_2$
preserves the radius in stereographic coordinates. By
\eqref{eq:polar-distance-identity} and
$|\zeta^2-\eta^2|\leq2|\zeta-\eta|$ for $|\zeta|=|\eta|=1$,
$W_2$ is $2$-Lipschitz in Euclidean coordinates. Norm preservation
gives the same bound in the chordal metric, hence a global Lipschitz
bound in the round metric. Since the finitely many $b_{D_i}$ are
bilipschitz, the chain estimate gives a Lipschitz bound for
$\mathcal F_0$. Near each interior point the glued metric agrees with
the intrinsic metric of the piece, since a chain leaving the piece
must first reach its boundary. Away from the seams and branch spheres the
local bilipschitz constants of $\mathcal F_0$ are uniformly bounded
by the singular value bounds for $W_2$ and the bilipschitz bounds
for the finitely many $b_{D_i}$. The seams and branch spheres pull back under $\rho$
to null sets. At almost every other point $DF_0$ has singular values uniformly
bounded above and away from zero. Its determinant is positive
because $F_0$ preserves orientation. Thus $F_0$ is Lipschitz and
quasiregular, with $J_{F_0}>0$ almost everywhere.

Every point of $C$ has norm at least $7/4$. Since $W_2$ preserves
radii, $\overline V$ lies in the interior of each block. Let
$\iota_i:V\to X$ denote its inclusion in $M_i$ and put
\[
 \theta_i=\rho^{-1}\circ\iota_i,\qquad
 U_i=\theta_i(V),\qquad i=1,3.
\]
On a slightly larger closed ball inside $M_i$, the inclusion is
locally bilipschitz and injective, hence bilipschitz by compactness.
Thus both charts extend bilipschitzly past $\overline V$.
Their images are disjoint, and \eqref{eq:base-cover-local-model}
follows from the choice of $b_D$.

\smallskip
\noindent\textup{(i)} Put $T=b_D(V)$ and extend $H$ by the identity
to $\Sn$. On $U_3$ we have
\[
 F=(b_D\circ H\circ b_D^{-1})\circ F_0.
\]
The homeomorphism $b_D\circ H\circ b_D^{-1}$ preserves orientation
and is the identity near $\partial T$. Since $W_2$ preserves radii,
$F$ agrees with $F_0$ near $\partial U_3$. Thus $F$ is a branched
cover with the same branch set, local winding models and local
indices as $F_0$. Both maps send $U_3$ onto $T$ and agree outside $U_3$
by \eqref{eq:degree-d-two-restrictions}. Their fibers over any
$y\notin T$ therefore agree, with the same local indices. Hence
$\deg F=\deg F_0=d$.

\smallskip
\noindent\textup{(ii)} Suppose $H(A_1)=A_2$. Since $W_2$ fixes
$P^*$ pointwise, $F$ maps each branch sphere $\rho^{-1}(P_i^*)$
homeomorphically onto an ambiently standard sphere
\[
 \Sigma_i=b_{D_i}(P^*)\quad(i\ne3),\qquad
 \Sigma_3=b_D(H(P^*)).
\]
Since $W_2^{-1}(V)=V$, the restrictions of $F$ to $U_1$ and $U_3$
are proper double covers of $T$ with full winding models given
by the target charts $b_D^{-1}$ and $H^{-1}\circ b_D^{-1}$,
respectively. Their branch-value sets are
\[
 \Sigma_1\cap T=b_D(A_1),\qquad \Sigma_3\cap T=b_D(A_2).
\]
These sets are distinct by Proposition~\ref{prop:doubling-obstruction}
and both contain $b_D(o)$. The remaining spheres lie
in pairwise disjoint balls outside $D$. Thus $\Sigma_1$ and
$\Sigma_3$ form the only intersecting pair. This proves
Theorem~\ref{thm:main-existence}\textup{(i)}.

Since $o,H^{-1}(o)\in A_1$, the unique preimages of $b_D(o)$ in
$U_1$ and $U_3$ are $x_1=\theta_1(o)$ and
$x_3=\theta_3(H^{-1}(o))$, respectively. Applying
Corollary~\ref{cor:common-domain} to the pair $(U_1,U_3)$ with
$b=b_D|_V$ proves the assertion about $F|_U$.
\end{proof}

\subsection{Radial compression and quasiregular approximation}
\label{subsec:regular-refinement}

The Lipschitz bound $L_j$ in
\eqref{eq:scale-independent-bilipschitz} grows with $j$.
We precompose $\Psi_j$ with a radial map $\chi_j$ that scales
distances by $1/L_j$ on $\chi_j^{-1}(\operatorname{supp}\Psi_j)$.
This gives a uniform Lipschitz bound for the compositions.

\begin{lemma}\label{lem:compression}
Let $\Psi_j$ be as in Section~\ref{subsec:single-point-levels} and
set $S_j=4L_jr_j$. There is an orientation-preserving radial
bilipschitz homeomorphism $\chi_j:\R^n\to\R^n$ such that both
$\chi_j$ and $H_j=\Psi_j\circ\chi_j$ are the identity outside
\[
 \mathcal A_j=\{X:r_j/4\leq|X|\leq S_j\}.
\]
Moreover, $H_j(P)=\Psi_j(P)$ and
\begin{equation}\label{eq:compressed-permutation-bounds}
 \Lip(H_j)\leq2,\qquad K_O(H_j)\leq(4L_j^2)^n.
\end{equation}
\end{lemma}

\begin{proof}
Define an increasing piecewise affine function
$f_j\colon[0,\infty)\to[0,\infty)$ to be the identity outside
$[r_j/4,S_j]$ and, on this interval, to join successively the points
\begin{equation}\label{eq:radial-compression-nodes}
 (r_j/4,r_j/4),\quad
 (L_jr_j/2,r_j/2),\quad
 (2L_jr_j,2r_j),\quad
 (4L_jr_j,4L_jr_j).
\end{equation}
Set
\[
 \chi_j(X)=f_j(|X|)\frac{X}{|X|}\quad(X\ne0),
 \qquad \chi_j(0)=0,
 \qquad H_j=\Psi_j\circ\chi_j.
\]
The three slopes in \eqref{eq:radial-compression-nodes} are
\[
 \frac1{2L_j-1},\qquad \frac1{L_j},\qquad 2-\frac1{L_j}.
\]
Thus the difference quotients of $f_j$, including $f_j(t)/t$ for
$t>0$, lie between $(2L_j)^{-1}$ and $2$.
By \eqref{eq:polar-distance-identity},
\[
 \frac{|X-Y|}{2L_j}\leq|\chi_j(X)-\chi_j(Y)|\leq2|X-Y|.
\]
Since $f_j$ is increasing and fixes $0$, $\chi_j$ preserves
orientation and maps $P$ onto itself.

The middle interval $[L_jr_j/2,2L_jr_j]$ maps linearly onto
$[r_j/2,2r_j]$. Hence \eqref{eq:single-point-support} gives
\[
 \chi_j^{-1}(\operatorname{supp}\Psi_j)
 \subset\{X:L_jr_j/2<|X|<2L_jr_j\}.
\]
On this annulus, $H_j(X)=\Psi_j(X/L_j)$ is $1$-Lipschitz by
\eqref{eq:scale-independent-bilipschitz}. Elsewhere $H_j=\chi_j$.
Subdividing line segments at the two boundary spheres yields
$\Lip(H_j)\leq2$. Also,
\[
 \Lip(H_j^{-1})\leq\Lip(\chi_j^{-1})\Lip(\Psi_j^{-1})\leq2L_j^2.
\]
As $H_j$ preserves orientation, its Jacobian is at least
$(2L_j^2)^{-n}$ almost everywhere. Thus
$K_O(H_j)\leq(4L_j^2)^n$. Finally, $H_j(P)=\Psi_j(P)$.
\end{proof}

\begin{proof}[Proof of Theorem~\ref{thm:main-existence}]
Fix $n,d,\Phi$ and take $F_0,\theta_1,\theta_3,b_D$ from
Proposition~\ref{prop:degree-d-construction}. These data are fixed
before the radii are chosen. Let $v_n$ be the volume of the
Euclidean unit ball. Since $b_D$ is conformal and $W_2$ has singular
values $2,1,\ldots,1$ almost everywhere, $K_O(b_D)=1$ and
$K_O(W_2)=2^{n-1}$. Choose
\[
 B\geq\max\{1,K_O(F_0),v_n\Lip(\theta_3)^n,
                  2^{n-1}K_O(\theta_3^{-1})\}.
\]
Choose $S_j>0$ successively and set $r_j=S_j/(4L_j)$ so that
\begin{equation}\label{eq:distortion-summability-radii}
 \begin{gathered}
 S_1<\tfrac14,\qquad S_{j+1}<r_j/8,\qquad
 r_j=S_j/(4L_j),\\
 BS_j^n\bigl[1+\Phi\bigl(B(4L_j^2)^n\bigr)\bigr]\leq2^{-j}.
 \end{gathered}
\end{equation}
This is possible because $L_j$ is independent of $r_j$ and
$\Phi(B(4L_j^2)^n)$ is finite.
In particular, \eqref{eq:single-point-scales} holds and the closed
annuli $\mathcal A_j$ are pairwise disjoint. Define $\chi$ to equal
$\chi_j$ on $\mathcal A_j$ and the identity elsewhere. Set
\[
 H=\Psi\circ\chi,\qquad
 H^{(N)}(X)=
 \begin{cases}
 H_j(X),&X\in\mathcal A_j,\quad 1\leq j\leq N,\\
 X,&\text{otherwise.}
 \end{cases}
\]
Each $\chi_j$ and $H_j$ maps $\mathcal A_j$ onto itself and fixes
its boundary pointwise. By \eqref{eq:single-point-support}, $H$
equals $H_j$ on $\mathcal A_j$ and the identity off their union.
Since $\diam\mathcal A_j\leq2S_j\to0$, the piecewise maps and
their inverses are continuous at $o$. Thus $H$ and $H^{(N)}$
are homeomorphisms equal to the identity near $\partial V$.

Subdivide a line segment at the boundary spheres of the first $N$
annuli. By \eqref{eq:compressed-permutation-bounds},
$\Lip(H^{(N)})\leq2$. On every remaining annulus the displacement
under $H$ is at most its diameter. Hence
\[
 \|H^{(N)}-H\|_\infty\leq2S_{N+1}\longrightarrow0,
 \qquad \Lip(H)\leq2.
\]
Use \eqref{eq:degree-d-two-restrictions} with $H$ and $H^{(N)}$
to define $F$ and $F_N$, respectively. Thus
\begin{equation}\label{eq:regularized-cover-local-form}
 F\circ\theta_3=b_D\circ H\circ W_2,\qquad
 F_N\circ\theta_3=b_D\circ H^{(N)}\circ W_2.
\end{equation}
Both maps agree with $F_0$ outside $\theta_3(V)$.
Proposition~\ref{prop:degree-d-construction}\textup{(i)} gives
\[
 \deg F=\deg F_N=d,\qquad B_{F_N}=B_F,\qquad
 i(x,F_N)=i(x,F)\quad(x\in\Sn).
\]
Since $\chi(A_1)=A_1$ and both $\chi$ and $\Psi$ fix $o$, we have
$H(A_1)=A_2$ and $H(o)=o$. By Proposition~\ref{prop:degree-d-construction}\mbox{\textup{(ii)}},
$F$ satisfies part \textup{(i)} of the theorem and has no
quasiregular representative on any domain containing
$x_1=\theta_1(o)$ and $x_3=\theta_3(o)$.

Put
\[
 L_*=\max\{\Lip(F_0),4\Lip(b_D|_V)\Lip(\theta_3^{-1})\}.
\]
On $\theta_3(V)$, \eqref{eq:regularized-cover-local-form} gives
$\Lip(F_N|_{\theta_3(V)})\leq L_*$ since $H^{(N)}$ and $W_2$ are
both $2$-Lipschitz in Euclidean coordinates. Since $S_1<1/4$ and
$W_2$ preserves radii, $F_N=F_0$ on the complement of
$\theta_3(\overline B(o,1/2))$. Subdividing a minimizing geodesic
into arcs subordinate to these two open sets gives
$\Lip(F_N)\leq L_*$. Moreover,
\[
 \|F_N-F\|_\infty\leq2\Lip(b_D|_V)S_{N+1}\longrightarrow0,
\]
so $\Lip(F)\leq L_*$ as well.

Let $E_j=\theta_3(\mathcal A_j)$. Since $W_2$ preserves radii,
on $E_j$ we have
\[
 F=b_D\circ H_j\circ W_2\circ\theta_3^{-1},\qquad
 F_N=\begin{cases}
 F,&j\leq N,\\
 F_0,&j>N.
 \end{cases}
\]
Outside $\bigcup_j E_j$ both maps agree with $F_0$, locally
except possibly at $x_3$. The boundaries $\partial E_j$ and
$\theta_3(P\cap V)$ are null sets. On
$\operatorname{int}E_j\setminus\theta_3(P\cap V)$ the factors
defining $F$ are orientation-preserving and locally bilipschitz.
In particular, preimages of null sets under these factors are
null, so the chain rule applies almost everywhere. This gives
$J_F>0$ and $J_{F_N}>0$ almost everywhere. The Lipschitz bound for
$\theta_3$, the choice of $B$ and
\eqref{eq:compressed-permutation-bounds} yield
\begin{equation}\label{eq:annular-distortion-estimates}
 \begin{aligned}
 \vol(E_j)&\leq v_n\Lip(\theta_3)^n S_j^n\leq BS_j^n,\\
 K_O(x,F)&\leq K_O(H_j)K_O(W_2)K_O(\theta_3^{-1})
          \leq B(4L_j^2)^n
 \end{aligned}
\end{equation}
for almost every $x\in E_j$. By monotonicity of $\Phi$ and
\eqref{eq:distortion-summability-radii},
\begin{align*}
 \int_{\Sn}\Phi(K_O(x,F))\,d\vol(x)
 &\leq \vol(\Sn)\Phi(B)+
 \sum_{j=1}^{\infty}BS_j^n\Phi\bigl(B(4L_j^2)^n\bigr)\leq \vol(\Sn)\Phi(B)+1.
\end{align*}
Since $E_j\subset\theta_3(\overline B(o,S_j))$ and $S_j\to0$,
each compact subset of $\Sn\setminus\{x_3\}$ meets only finitely
many $E_j$. Thus $K_O(\cdot,F)$ is locally essentially bounded
there. If $K_O(F)<\infty$, the Lipschitz map $F$ would itself be
quasiregular, contrary to the conclusion for $U=\Sn$. This proves
\textup{(ii)}.

Each $F_N$ is quasiregular, since
\[
 K_O(F_N)\leq B\max_{1\leq j\leq N}(4L_j^2)^n<\infty.
\]
The differentials of $F_N$ and $F$ agree almost everywhere off
$\bigcup_{j>N}E_j$. Their Hilbert--Schmidt norms in the ambient
space $\R^{n+1}$ are bounded by $\sqrt n L_*$ almost everywhere.
Hence for $1\leq p<\infty$,
\[
 \int_{\Sn}|DF_N-DF|^p\,d\vol
 \leq B(2\sqrt n L_*)^p\sum_{j>N}S_j^n\longrightarrow0.
\]
Together with uniform convergence, this proves strong convergence
in $W^{1,p}(\Sn)$.

The outer distortion functions also agree almost everywhere off
$\bigcup_{j>N}E_j$. On $E_j$ with $j>N$ we have $F_N=F_0$.
Consequently, \eqref{eq:distortion-summability-radii} and
\eqref{eq:annular-distortion-estimates} give
\begin{align*}
 \|\Phi(K_O(\cdot,F_N))-\Phi(K_O(\cdot,F))\|_{L^1(\Sn)}
 &\leq B\Phi(B)\sum_{j>N}S_j^n+\sum_{j>N}2^{-j}\\
 &\leq (1+\Phi(B))2^{-N}.
\end{align*}
This estimate requires no continuity of $\Phi$.

Finally, $K_O(\cdot,F)\leq B$ almost everywhere off $\bigcup_j E_j$
and $K_O(F)=\infty$. The essential suprema on the individual
annuli are therefore unbounded. Since $F_N=F$ on the first $N$
annuli,
\[
 K_O(F_N)\geq
 \max_{1\leq j\leq N}\operatorname*{ess\,sup}_{x\in E_j}K_O(x,F)
 \longrightarrow\infty.
\]
This completes the proof of \textup{(iii)}.
\end{proof}

\begin{remark}
For the $H$ used in Theorem~\ref{thm:main-existence}, the extension
by the identity is Lipschitz in the round metric. Indeed, the
Euclidean and round metrics are bilipschitz equivalent on
$\overline V$, and $H$ fixes a neighborhood of $\partial V$.
Put $k=n-2$, $G_3=b_D\circ H$ and $G_i=b_{D_i}$ for $i\ne3$.
Each $\Sigma_i=G_i(P^*)$ is an injective Lipschitz image of a
round $k$-sphere. Thus $F(B_F)=\bigcup_{i=1}^{d-1}\Sigma_i$ is
$k$-rectifiable and
\[
 \mathcal H^k(F(B_F))\leq
 \mathcal H^k(P^*)\sum_{i=1}^{d-1}\Lip(G_i)^k<\infty.
\]
\end{remark}

\subsection{The subdomain problem for concentric balls}
\label{subsec:euclidean-subdomain}

To answer the subdomain question of Martio, Rickman and
V\"ais\"al\"a \cite[Section~4.11]{MartioRickmanVaisala1971}, we pass
to Euclidean coordinates. Since $\Phi$ is arbitrary, a fixed
multiplicative increase in the distortion could destroy
integrability. We therefore use conformal coordinates near $x_3$.

\begin{proposition}\label{prop:euclidean-subdomain}
Let $n\geq3$ and $d\geq4$ be integers and let
$\Phi:[1,\infty)\to[0,\infty)$ be finite-valued and nondecreasing.
Write $B_r=B(0,r)\subset\R^n$ and $\xi=e_1/2$, where $e_1$ is the
first coordinate vector. There exist an open neighborhood
$\Omega_0\subset\R^n$ of $\overline B_2$ and a branched cover
$f:\Omega_0\to\R^n$ such that $f|_{B_2}$ is Lipschitz, each fiber
contains at most $d$ points and every branch point has local model
$W_2$. Moreover, $J_f>0$ almost everywhere and
\[
 \int_{B_2}\Phi(K_O(x,f))\,dx<\infty.
\]
The points $0$ and $\xi$ are branch points with $f(0)=f(\xi)$.
For every domain $G\Subset B_2$ containing both points,
$f|_G:G\to f(G)$ has no quasiregular representative.
In particular, one may take $G=B_1$.
\end{proposition}

\begin{proof}
Take $F,x_1,x_3$ from Theorem~\ref{thm:main-existence} for the
given $\Phi$. Choose $a\ne F(x_3)$ in $\Sn$ and $p\in F^{-1}(a)$.
Let $\sigma$ and $\tau$ be orientation-preserving stereographic
charts with poles $p$ and $a$, respectively. Translate $\sigma$
so that $\sigma(x_3)=0$. The set
$\sigma(F^{-1}(a)\setminus\{p\})$ is finite and omits $0$.
Dilating $\sigma$ if necessary, we obtain
\[
 \overline B_2\subset\Omega_0
 :=\sigma\bigl(\Sn\setminus F^{-1}(a)\bigr).
\]
Put $z=\sigma(x_1)$. We need an orientation-preserving smooth
diffeomorphism $k$ of $\Omega_0$ taking $\xi$ to $z$ and fixing
a neighborhood of $0$. If $\xi=z$, take the identity. Otherwise
join $\xi$ to $z$ by a polygonal path in $\Omega_0\setminus\{0\}$,
which is $\R^n$ with finitely many points removed. For each segment
$[u,v]$, take a smooth cutoff $\eta$ supported compactly in this
punctured domain and equal to $1$ near $[u,v]$. The compactly
supported vector field $x\mapsto\eta(x)(v-u)$ has a global flow.
The trajectory from $u$ is $u+t(v-u)$ for $0\leq t\leq1$.
Composing the time-one maps in the order of the segments gives
the required $k$.

Set
\[
 \psi=\sigma^{-1}\circ k,\qquad
 f=\tau\circ F\circ\psi:\Omega_0\longrightarrow\R^n .
\]
The map $\psi$ is a diffeomorphism onto $\Sn\setminus F^{-1}(a)$,
so $f$ is a branched cover with the asserted fiber bound and local
models. Since $\psi(0)=x_3$ and $\psi(\xi)=x_1$, the points $0$
and $\xi$ are branch points in one fiber. The smooth
orientation-preserving changes of coordinates give local Lipschitz
continuity and $J_f>0$ almost everywhere. Compactness of
$\overline B_2$ and subdivision of line segments in $B_2$ give
a Lipschitz bound on $B_2$.

Choose $0<\rho<1$ so that $k$ fixes a neighborhood of
$\overline B_\rho$. Both coordinate changes are conformal on
the relevant sets, so $K_O(x,f)=K_O(\sigma^{-1}(x),F)$ almost
everywhere on $B_\rho$. By \eqref{eq:main-integrability},
\[
 \begin{aligned}
 \int_{B_\rho}\Phi(K_O(x,f))\,dx
 &=\int_{\sigma^{-1}(B_\rho)}\Phi(K_O(y,F))J_\sigma(y)\,d\vol(y)\\
 &\leq\max_{\sigma^{-1}(\overline B_\rho)}J_\sigma
       \int_{\Sn}\Phi(K_O(y,F))\,d\vol(y)<\infty.
 \end{aligned}
\]
For $L=\overline B_2\setminus B_\rho$, the compact set $\psi(L)$
avoids $x_3$. By Theorem~\ref{thm:main-existence}\textup{(ii)}
and the chain rule, there is $C_L<\infty$ such that
\[
 K_O(x,f)\leq K_O(\psi(x),F)K_O(x,\psi)\leq C_L
 \qquad\text{for almost every }x\in L.
\]
The integral over $L$ is at most $|L|\Phi(C_L)$.

Finally, let $G\Subset B_2$ contain $0$ and $\xi$.
Then $U=\psi(G)$ contains $x_1$ and $x_3$. If
$h\circ(f|_G)\circ g$ were quasiregular for homeomorphisms
$g:D\to G$ and $h:f(G)\to E$, the identity
\[
 h\circ(f|_G)\circ g
 =(h\circ\tau|_{F(U)})\circ(F|_U)\circ(\psi|_G\circ g)
\]
would give a quasiregular representative of $F|_U$, contrary to
Theorem~\ref{thm:main-existence}.
\end{proof}

\section{Degree and topological equivalence}\label{sec:degree-regularity}

The examples in Theorem~\ref{thm:main-existence} have two branch
points in one fiber. We show that in dimension three every branched
self-cover with local winding models and at most one branch point
per fiber admits a quasiregular representative. We then give a
criterion in terms of Lipschitz coordinates and show that covers
admitting quasiregular representatives are not closed under composition.

\subsection{The least degree in dimension three}
\label{subsec:three-dimensional-low-degree}

\begin{proposition}\label{prop:low-degree-three}
Let $f:\mathbb S^3\to\mathbb S^3$ be a branched cover with local
winding models. If $f|_{B_f}$ is injective, then $f$ admits a
quasiregular representative. In particular, every such cover of
degree at most three admits a quasiregular representative.
\end{proposition}

\begin{proof}
Suppose that $f|_{B_f}$ is injective. If $B_f=\varnothing$, then
$f$ is a covering map by compactness. Since $\mathbb S^3$ is simply
connected, $f$ is a homeomorphism and $f\circ f^{-1}$ is the required
representative.

Assume $B_f\ne\varnothing$. By the local winding models, $B_f$
is a compact one-dimensional manifold without boundary and hence
a finite disjoint union of circles. By compactness, $f|_{B_f}$
is a homeomorphism onto $A=f(B_f)$.

Fix $y=f(x)\in A$ with $x\in B_f$ and choose a winding chart
on a neighborhood $U$ of $x$. By injectivity, $y$ does not belong
to the compact set $f(B_f\setminus U)$. Choose a neighborhood
$V_y\subset f(U)$ of $y$ that misses this set and is a ball in
the target winding coordinates. Then
\begin{equation}\label{eq:whole-branch-image-flat}
 A\cap V_y=f(B_f\cap U)\cap V_y.
\end{equation}
In these coordinates the right-hand side is the intersection of
the ball with the winding axis. Thus $A$ is a locally flat link.

By Bing's tameness theorem \cite{Bing1954}, an ambient
homeomorphism $h_0$ takes $A$ to a polygonal link. Thus the
branch-value set of $h_0\circ f$ is a finite simplicial
$1$-complex. By Luisto and Prywes
\cite[Theorem~1.2]{LuistoPrywes2021}, $h_0\circ f$, and hence $f$,
has a piecewise linear representative. By Moise's uniqueness
theorem \cite{Moise1952}, both its source and its target are
piecewise linearly homeomorphic to the boundary of a regular
$4$-simplex $\Delta\subset\R^4$ centered at the origin. Write
$q:\partial\Delta\to\partial\Delta$ for the resulting map.

Postcompose with a reflection preserving $\Delta$ if necessary
to make $q$ orientation preserving. Choose finite subdivisions
making $q$ simplicial. On each $3$-simplex $\sigma$, the linear part
$L_\sigma$ of $q|_\sigma$ has full rank, since a nonzero kernel
would give a nondegenerate segment in a fiber. In oriented
orthonormal coordinates on the source and image simplices,
$\det L_\sigma>0$. Thus, for $x$ in the relative interior of
$\sigma$,
\begin{equation}\label{eq:finite-pl-distortion}
 K_O(x,q)=\frac{\|L_\sigma\|^3}{\det L_\sigma}
 \leq\max_{\dim\tau=3}\frac{\|L_\tau\|^3}{\det L_\tau}<\infty.
\end{equation}
The finite triangulation makes $q$ Lipschitz for the intrinsic
polyhedral metric, and the $2$-skeleton is null. Radial projection
$r:\partial\Delta\to\mathbb S^3$ is bilipschitz, since $r$ and its
inverse have bounded derivatives on corresponding faces and spherical
simplices. Thus $r\circ q\circ r^{-1}$ is Lipschitz with bounded
outer distortion by \eqref{eq:finite-pl-distortion} and is therefore
quasiregular.
\par
Finally, each branch point has local index at least two. Hence
for every $y\in\mathbb S^3$,
\[
 2\#\bigl(B_f\cap f^{-1}(y)\bigr)
 \leq\sum_{x\in f^{-1}(y)}i(x,f)=\deg f.
\]
If $\deg f\leq3$, no fiber contains two branch points, so
$f|_{B_f}$ is injective.
\end{proof}

Together with Theorem~\ref{thm:main-existence}, this shows that
four is the least degree of a branched self-cover of $\mathbb S^3$
with local winding models and no quasiregular representative.

\subsection{Lipschitz coordinates along the branch values}
\label{subsec:conditional-lipschitz-positive}

Suppose that the target carries a compatible Lipschitz structure
whose charts straighten the entire branch-value set locally.
We lift these charts to construct a Lipschitz structure on the
source.

\begin{proposition}\label{prop:conditional-lipschitz-positive}
Let $n\geq3$, $n\ne4$, and let $f:\Sn\to\Sn$ be a branched cover
with local winding models. Put $A=f(B_f)$. Suppose that the target
admits a compatible Lipschitz structure in which each $y\in A$
has a chart $\beta:V_y\to\R^n$ onto an open set such that
\[
 \beta(A\cap V_y)=P\cap\beta(V_y),
 \qquad P=\{0\}\times\R^{n-2}.
\]
Then $f$ admits a quasiregular representative.
\end{proposition}

\begin{proof}
As before, we may assume $B_f\ne\varnothing$. Fix $x\in B_f$ and
a winding neighborhood $U$ of $x$. The local
model makes $f|_{B_f\cap U}$ an embedding into $A$. Both
$B_f\cap U$ and $A$ are $(n-2)$-manifolds without boundary, the
latter by the chart assumption. By invariance of domain
\cite[Theorem~2B.3]{Hatcher2002}, $f(B_f\cap U)$ is open in $A$.
Shrinking $V_y$ about $y=f(x)$, we can therefore arrange that
$A\cap V_y\subseteq f(B_f\cap U)$. This gives
\eqref{eq:whole-branch-image-flat}, so the original winding chart
and the new target chart flatten the same set near $y$.

We claim that any homeomorphism germ
$b:(\R^n,P,0)\to(\R^n,P,0)$ lifts to a homeomorphism germ
$\widetilde b$ satisfying
\begin{equation}\label{eq:winding-coordinate-lift}
 W_m\circ\widetilde b=b\circ W_m.
\end{equation}
Choose a small ball $B$ centered at $0$ on which $b$ is defined
and $b^{-1}(P)\cap B=P\cap B$. We have $W_m^{-1}(B)=B$.
Identify the fundamental groups of $B\setminus P$ and
$\R^n\setminus P$ with $\mathbb Z$ using meridians. Since $W_m$
induces multiplication by $m$, we have
\[
 (b\circ W_m)_*\pi_1(B\setminus P)
 \subseteq m\mathbb Z
 =(W_m)_*\pi_1(\R^n\setminus P).
\]
The covering space lifting criterion
\cite[Proposition~1.33]{Hatcher2002} gives a lift of $b\circ W_m$
through $W_m$ on $B\setminus P$.
Set $\widetilde b(p)=b(p)$ for $p\in B\cap P$. This extension
is continuous because $W_m$ preserves the normal radius and the
axial coordinates. Indeed, $W_m(\widetilde b(X))\to b(p)\in P$
as $X\to p$, which forces $\widetilde b(X)\to b(p)$.

Lift $b^{-1}$ in the same way. Each composition of the two lifts
is a lift of $W_m$ through itself. On a sufficiently small ball
with $P$ removed, connectedness forces each composition to be a
rotation of the normal plane through a multiple of $2\pi/m$.
This extends across $P$ by continuity. Composing with the inverse
rotations gives a left inverse and a right inverse for $\widetilde b$
as germs. These inverses agree, so $\widetilde b$ is a
homeomorphism germ.

Let $\alpha_0,\beta_0$ be the original winding coordinates, so that
$\beta_0\circ f=W_m\circ\alpha_0$. Center the flattening chart
$\beta$ at $y$ by a translation along $P$. By
\eqref{eq:whole-branch-image-flat}, the germ
$b=\beta\circ\beta_0^{-1}$ preserves $P$. With
$\alpha=\widetilde b\circ\alpha_0$, we obtain
\[
 \beta\circ f=b\circ W_m\circ\alpha_0=W_m\circ\alpha.
\]
At a regular point, pull back any target chart by a local
homeomorphic restriction of $f$.

At regular points the new source transitions are locally bilipschitz
because the target transitions are locally bilipschitz and $W_m$
is locally bilipschitz off $P$. At a branch point in an
overlap the two winding orders agree, since both equal the local
index. Denote the source and target transitions by $\widetilde b$
and $b$, respectively. They satisfy \eqref{eq:winding-coordinate-lift},
and now $b$ is locally bilipschitz.

Shrink the charts so that $b$ and $b^{-1}$ have Lipschitz constant
at most $L$ on the relevant neighborhoods. Off $P$ the singular
values of $W_m$ are $m,1,\ldots,1$, so every local inverse branch
is $1$-Lipschitz on sufficiently small balls. Since $W_m$ is
$m$-Lipschitz, $\widetilde b$ is locally $mL$-Lipschitz off $P$.
In a small coordinate ball a segment contained in $P$ satisfies
the same bound because $\widetilde b|_P=b|_P$. Every other segment
meets $P$ in at most one point. Subdivide at that point if needed
and use the local bound along each part, passing to the endpoints
by continuity. The same argument applies to $\widetilde b^{-1}$.
Thus the source charts define a compatible Lipschitz structure.

Since $n\ne4$, Sullivan's uniqueness theorem \cite{Sullivan1979},
as stated in \cite[Theorem~1.1]{RosenbergWeinberger1993}, gives
locally bilipschitz homeomorphisms $s$ and $t$ from the source
and target with these structures to the standard sphere. Both
may be chosen isotopic to the identity. Hence
$q=t\circ f\circ s^{-1}$ preserves orientation.

In local coordinates $q$ is the composition of locally bilipschitz
maps with either the identity or $W_m$. Since
$K_O(W_m)=m^{n-1}$ and $m\leq\deg f$, a finite subcover gives a
uniform distortion bound. The map $q$ is locally Lipschitz and is
locally bilipschitz off $s(B_f)$, which is null since it is locally
a bilipschitz image of a subset of $P$.
Thus $J_q>0$ almost everywhere and $q$ is quasiregular.
\end{proof}

\subsection{Failure of closure under composition}
\label{subsec:explicit-fourfold}

Let $f_1,f_2$ be branched self-covers of $\Sn$. If homeomorphisms
$g,k,h$ of $\Sn$ make both $k\circ f_1\circ g$ and
$h\circ f_2\circ k^{-1}$ quasiregular, then their composition
$h\circ f_2\circ f_1\circ g$ is quasiregular. Such common coordinates
on the intermediate sphere need not exist even when both factors
are topologically equivalent to $W_2$.

\begin{proposition}\label{prop:explicit-fourfold}
For every $n\geq3$ there exists an orientation-preserving
homeomorphism $H:\Sn\to\Sn$ such that
\[
 F_4=W_2\circ H\circ W_2
\]
is a branched cover of degree four with local model $W_2$ at
every branch point and no quasiregular representative.
\end{proposition}

\begin{proof}
Write $W=W_2$ and $k=n-2$. We place the configuration from
Section~\ref{sec:single-point-patches} in a ball disjoint from
$P^*$ so that the outer winding map has two inverse branches there.
For $\varepsilon=1/8$, set
\[
 a(z,u)=(1+\varepsilon z,\varepsilon u),\quad
 \widehat V=a(V),\quad \widehat A_i=a(A_i)\quad(i=1,2).
\]
The homeomorphism $\widehat\Psi=a\circ\Psi\circ a^{-1}$ fixes
$a(o)=(1,0)$, is the identity off a compact subset of $\widehat V$,
and takes $\widehat A_1$ onto $\widehat A_2$.
Since $\operatorname{Re}z>0$ on $\widehat V$, we may use
$-\pi/2<\arg z<\pi/2$ and put
\[
 s_\pm(z,u)=\bigl(\pm|z|e^{i\arg(z)/2},u\bigr),\qquad
 V_\pm=s_\pm(\widehat V).
\]
Then $W^{-1}(\widehat V)=V_+\sqcup V_-$ and
$W|_{V_\pm}:V_\pm\to\widehat V$ has inverse $s_\pm$.

We first move $P^*$ to a sphere disjoint from $P^*$ whose
intersections with $V_+$ and $V_-$ are the flat patches
$s_+(\widehat A_1)$ and $s_-(\widehat A_1)$. We then modify only
the second patch. Write $X=(x,y,u)\in\R^2\times\R^k$ and
$c=(1,0,0)$. Consider the inversion and reflection
\[
 I(X)=c+\frac{2(X-c)}{|X-c|^2},\qquad
 J(x,y,u)=(x,1-y,u).
\]
On $\Sn$ we have $I(c)=\infty$, $I(\infty)=c$ and
$J(\infty)=\infty$. Since
\[
 (J\circ I)(0,0,u)
 =\left(\frac{|u|^2-1}{1+|u|^2},1,
             \frac{2u}{1+|u|^2}\right)
\]
and $(J\circ I)(\infty)=(1,1,0)$, it follows that
\[
 (J\circ I)(P^*)=\{(x,1,u):x^2+|u|^2=1\}.
\]
To create two flat patches, define $R:\R^{k+1}\to\R^{k+1}$ by
\[
 R(x,u)=\frac{\sqrt{x^2+|u|^2}}{\max\{|x|,|u|\}}(x,u)
 \quad ((x,u)\ne0),\qquad R(0)=0.
\]
The multiplier is constant on rays and lies in $[1,\sqrt2]$.
Its reciprocal gives the inverse multiplier. Thus $R$ is a
homeomorphism taking the unit sphere onto
$\{\max\{|x|,|u|\}=1\}$. Let $D$ apply $R$ to $(x,u)$ and fix $y$,
and put
\[
 S(x,y,u)=(x,y-x^2,u),\qquad H_0=S\circ D\circ J\circ I.
\]
Both $D$ and $S$ extend to $\Sn$ fixing $\infty$. They are isotopic
to the identity by interpolating the multiplier of $R$ with $1$
and replacing $x^2$ by $t x^2$, $0\leq t\leq1$, respectively.
Since $I$ and $J$ both reverse orientation, $H_0$ preserves it.
We obtain
\[
 \Gamma=H_0(P^*)
 =\{(x,1-x^2,u):\max\{|x|,|u|\}=1\}.
\]
The compact set $\Gamma$ misses $P^*$, since $x$ and $1-x^2$
cannot vanish simultaneously. On $V_\pm$ we have $|u|<\varepsilon$
and $\pm x>0$. Thus a point of $\Gamma\cap V_\pm$ must have
$x=\pm1$ and $y=0$. Conversely, for $|u|<\varepsilon$ the point
$(\pm1,0,u)$ belongs to $\Gamma$ and equals $s_\pm(1,u)$.
It follows that
\[
 \Gamma\cap V_\pm=s_\pm(\widehat A_1),\qquad
 H_0(0)=(-1,0),\qquad H_0(\infty)=(1,0).
\]
We change only the patch in $V_-$. Set
\[
 T(\xi)=
 \begin{cases}
 s_-\circ\widehat\Psi\circ W(\xi),&\xi\in V_-,\\
 \xi,&\xi\notin V_-,
 \end{cases}
 \qquad H=T\circ H_0.
\]
On $V_-$ the map $T$ is conjugate to $\widehat\Psi|_{\widehat V}$
by $s_-$. It agrees with the identity near $\partial V_-$ and
therefore defines a homeomorphism of $\Sn$. Since $T$ is the
identity on $V_+$, it preserves orientation, as does $H$.
Moreover, $T$ fixes $P^*$ pointwise and fixes $(-1,0)$ because
$\widehat\Psi(1,0)=(1,0)$. Consequently,
\begin{equation}\label{eq:explicit-final-patches}
 \begin{gathered}
 H(P^*)\cap P^*=\varnothing,\qquad
 H(P^*)\cap V_+=s_+(\widehat A_1),\qquad
 H(P^*)\cap V_-=s_-(\widehat A_2),\\
 H(0)=(-1,0),\qquad H(\infty)=(1,0).
 \end{gathered}
\end{equation}
The map $F_4=W\circ H\circ W$ is open, has finite fibers and
preserves orientation. Its degree is $2\cdot1\cdot2=4$. By
multiplicativity of the local index,
\[
 i(X,F_4)=i(X,W)\,i(H(W(X)),W).
\]
Since $W$ fixes $P^*$ pointwise and $H(P^*)\cap P^*=\varnothing$,
the two factors cannot both be $2$. Hence
\[
 B_{F_4}=P^*\sqcup W^{-1}(H^{-1}(P^*)).
\]
At each branch point exactly one winding map branches and the
other maps are local homeomorphisms. Thus the local model is $W_2$.

Set $G_\pm=H^{-1}(V_\pm)$ and $U_\pm=W^{-1}(G_\pm)$.
By \eqref{eq:explicit-final-patches}, $\infty\in G_+$ and
$0\in G_-$. The sets $G_+$ and $G_-$ are disjoint domains.
Since $W:\Sn\to\Sn$ is proper and $U_\pm=W^{-1}(G_\pm)$, each
restriction $W:U_\pm\to G_\pm$ is proper. Every component of
$U_\pm$ is both open and closed in $U_\pm$. Its image is open by
openness of $W$ and closed in $G_\pm$ by properness. Thus each
component maps onto
$G_\pm$. The singleton fibers $W^{-1}(\infty)=\{\infty\}$ and
$W^{-1}(0)=\{0\}$ now imply that $U_+$ and $U_-$ are connected.

Since $W\circ H:G_\pm\to\widehat V$ is a homeomorphism, the
restrictions $F_4|_{U_\pm}:U_\pm\to\widehat V$ are proper double
covers with branch-value sets
\[
 (W\circ H)(G_\pm\cap P^*)
 =W\bigl(V_\pm\cap H(P^*)\bigr)
 =\begin{cases}
    \widehat A_1 & \text{for }U_+,\\
    \widehat A_2 & \text{for }U_-.
   \end{cases}
\]

To verify the full winding models, let $\iota(X)=X/|X|^2$ for
$X\in\R^n\setminus\{0\}$ and let $\iota$ interchange $0$ and
$\infty$. Homogeneity and norm preservation give
$W\circ\iota=\iota\circ W$. Since $0\notin G_+$ and
$\infty\notin G_-$, both $O_\pm$ below lie in $\R^n$. We obtain
\begin{equation}\label{eq:explicit-full-models}
 \begin{gathered}
 O_+=\iota(G_+),\quad O_-=G_-,\qquad
 \ell_+=\iota|_{U_+},\quad\ell_-=\operatorname{id}|_{U_-},\\
 k_+=(W\circ H\circ\iota)|_{O_+},\qquad
 k_-=(W\circ H)|_{O_-},\qquad
 F_4|_{U_\pm}=k_\pm\circ W\circ\ell_\pm.
 \end{gathered}
\end{equation}
Here $k_\pm:O_\pm\to\widehat V$ are homeomorphisms. The
commutation relation gives
$\ell_\pm(U_\pm)=W^{-1}(O_\pm)\subset\R^n$. Thus
$\alpha=\ell_\pm$ and $\beta=k_\pm^{-1}$ give the full winding
models in \eqref{eq:model}. The unique preimages of $a(o)$ in
$U_+$ and $U_-$ are $\infty$ and $0$, respectively. By
Corollary~\ref{cor:common-domain} with $b=a|_V$, the restriction
of $F_4$ to any domain containing both points, including $\Sn$
itself, has no quasiregular representative.
\end{proof}

For $f_1=H\circ W_2$ and $f_2=W_2$ we have
\[
 H^{-1}\circ f_1=W_2=f_2,\qquad f_2\circ f_1=F_4.
\]
Both factors admit quasiregular representatives, but their
composition admits none. In particular, no common choice of
coordinates on the intermediate sphere works for both factors.

\section{Bounded length distortion and higher homology}\label{sec:metric}

Heinonen and Semmes \cite[Question~27]{HeinonenSemmes1997} asked
whether, for every branched self-cover $f:\Sn\to\Sn$, $n\geq3$,
there exists a compatible Ahlfors $n$-regular, linearly locally
contractible metric on the source for which $f$ has bounded length
distortion with respect to the round metric on the target.
Guo and Williams announced a negative answer in
\cite[Corollary~3.3]{GuoWilliams2016} and subsequently proved it in
\cite[Corollary~1.10]{GuoWilliams2026}.

Proposition~\ref{prop:no-metric-realization} shows that the covers
constructed in Theorem~\ref{thm:main-existence} and
Proposition~\ref{prop:explicit-fourfold} cannot have bounded length
distortion even if both spheres are equipped with arbitrary
compatible Ahlfors $n$-regular, linearly locally contractible
metrics. Indeed, each
cover has two restrictions onto a common target domain. Bounded length
distortion would force their branch-value sets to have local
bounded turning in the same target metric, contrary to
Proposition~\ref{prop:doubling-obstruction}.

We also show that bounded turning alone does not imply the
higher-dimensional filling estimates. For every $n\geq4$, we
construct a uniformly porous, quasiconvex branch-value set for
which the linear filling radius bound fails in dimension $n-3$.

\subsection{Length distortion and full inverse images}
\label{subsec:metric-preimages}

A metric is \emph{compatible} if it induces the given topology.
A metric space is \emph{$c$-quasiconvex}, $c\geq1$, if any two
points can be joined by a path of length at most $c$ times their
distance. It is \emph{linearly locally contractible} if there are
$\lambda\geq1$ and $r_*>0$ such that
$B(x,r)\hookrightarrow B(x,\lambda r)$ is null-homotopic for every
$x$ and $0<r<r_*$. Following the terminology of Martio and
V\"ais\"al\"a \cite{MartioVaisala1988}, we say that a branched cover
$f:X\to Y$ has \emph{bounded length distortion} with constant
$L\geq1$, or is $L$-BLD, if
\begin{equation}\label{eq:metric-length-inequalities}
 L^{-1}\operatorname{length}_X(\gamma)
 \leq\operatorname{length}_Y(f\circ\gamma)
 \leq L\operatorname{length}_X(\gamma)
\end{equation}
for every continuous path $\gamma$ in $X$, with infinite lengths
allowed.

\begin{lemma}\label{lem:metric-preimages}
Let $f:X\to Y$ be an $L$-BLD branched cover between compact metric
$n$-manifolds. Suppose that $X$ and $Y$ are $c_X$- and
$c_Y$-quasiconvex, respectively, and linearly locally contractible
with constants $\lambda_X$ and $\lambda_Y$. Let $U\subseteq X$
and $V\subseteq Y$ be domains such that $p=f|_U:U\to V$ is a proper
surjection with a full winding model of order $m\geq2$. Set
\[
 A=p(B_p),\qquad M=2\max\{\lambda_Y,\lambda_X L^2c_Xc_Y\}.
\]
For $a\in A$ write $T_s=B_Y(a,s)$ and $X_s=p^{-1}(T_s)$.
For every compact $K\Subset V$ there exists $s_K>0$ such that,
whenever $a\in A\cap K$ and $0<s<s_K$, we have $T_{Ms}\Subset V$
and both inclusions
\begin{equation}\label{eq:metric-null-inclusions}
 X_s\hookrightarrow X_{Ms},\qquad T_s\hookrightarrow T_{Ms}
\end{equation}
are null-homotopic.
\end{lemma}

\begin{proof}
The upper inequality in \eqref{eq:metric-length-inequalities} and
quasiconvexity of $X$ imply
\begin{equation}\label{eq:metric-lipschitz}
 d_Y(f(z),f(w))\leq Lc_Xd_X(z,w).
\end{equation}
We may assume $K\cap A\ne\varnothing$. Let $\alpha,\beta$ be the
charts in \eqref{eq:model}. Since $\beta(A)=\beta(V)\cap P$,
$K\cap A$ is compact, and so is $p^{-1}(K\cap A)$ by properness.
Thus
\[
 \delta_X=\dist_X(p^{-1}(K\cap A),X\setminus U)>0,\qquad
 \delta_Y=\dist_Y(K,Y\setminus V)>0,
\]
where the distance to the empty set is infinite. With $r_X^*,r_Y^*$
the contractibility thresholds, choose
\[
 0<s_K<\min\left\{
 \frac{r_X^*}{Lc_Y},\frac{\delta_X}{\lambda_XLc_Y},
 r_Y^*,\frac{\delta_Y}{M}\right\}.
\]
For $a\in A\cap K$ and $0<s<s_K$, this gives $T_{Ms}\Subset V$.
Write $p^{-1}(a)=\{x\}$. For $z\in X_s$, join $p(z)$ to $a$
by a path $\gamma:[0,1]\to Y$ of length less than $c_Ys$.
Then $\gamma\subset T_{c_Ys}\subset T_{Ms}$. Write
$\beta(\gamma(t))=(w(t),u(t))$. On each component of
$\{t:w(t)\ne0\}$ choose a continuous argument $\theta$ of $w$.
If $w(0)\ne0$, choose the argument on the initial component to
give $\widetilde\gamma(0)=z$ in the formula
\[
 \alpha(\widetilde\gamma(t))=
 \begin{cases}
 (|w(t)|e^{i\theta(t)/m},u(t)),&w(t)\ne0,\\
 (0,u(t)),&w(t)=0.
 \end{cases}
\]
The right-hand side lies in $\alpha(U)=W_m^{-1}(\beta(V))$ and
is continuous at zeros of $w$ because the normal radius is $|w(t)|$.
If $w(0)=0$, the fiber over $p(z)$ is a singleton, so the lift
again starts at $z$. It ends at $x$ since $p^{-1}(a)=\{x\}$.
The lower bound in \eqref{eq:metric-length-inequalities} gives
\[
 d_X(z,x)\leq\operatorname{length}_X(\widetilde\gamma)
 \leq L\operatorname{length}_Y(\gamma)<Lc_Ys .
\]
By the choice of $s_K$, $B_X(x,\lambda_XLc_Ys)\subset U$.
Since $\lambda_XL^2c_Xc_Y\leq M$, \eqref{eq:metric-lipschitz}
now gives
\[
 X_s\subset B_X(x,Lc_Ys)
 \subset B_X(x,\lambda_XLc_Ys)\subset X_{Ms}.
\]
The middle inclusion is null-homotopic by linear local
contractibility of $X$. Likewise $T_s\hookrightarrow T_{\lambda_Ys}$
is null-homotopic and $T_{\lambda_Ys}\subset T_{Ms}$.
\end{proof}

\subsection{Bounded turning under changes of both metrics}
\label{subsec:metric-turning}

\begin{proposition}\label{prop:metric-turning}
Under the hypotheses of Lemma~\ref{lem:metric-preimages}, for each
compact $K\Subset V$ there exists $r_K>0$ such that if $a\in A\cap K$,
$b\in A$ and $0<d_Y(a,b)<r_K$, then $a$ and $b$ can be joined by
a path $\gamma$ with
\[
 \gamma\subset A,\qquad \diam_Y\gamma\leq4c_YM^2d_Y(a,b).
\]
\end{proposition}

\begin{proof}
Fix a prime $\ell\mid m$ and take coefficients in $\mathbb F_\ell$.
We first record a consequence of Lemma~\ref{lem:cyclic-chain-model}
that uses only the full winding model \eqref{eq:model}.
Let $T\subseteq T'\subseteq T''\subseteq V$ be open and $j\geq1$.
Suppose the inclusions induce zero maps
\[
 H_j(p^{-1}(T))\longrightarrow H_j(p^{-1}(T')),\qquad
 H_{j+1}(T')\longrightarrow H_{j+1}(T'').
\]
Then
\begin{equation}\label{eq:metric-auxiliary-vanishing}
 H_j(U'_*(T))\longrightarrow H_j(U'_*(T''))
 \quad\text{is zero}.
\end{equation}
Indeed, \eqref{eq:cyclic-projection} gives the natural exact sequence
\[
 H_{j+1}(T')\longrightarrow H_j(U'_*(T'))
 \longrightarrow H_j(p^{-1}(T')).
\]
The image in the middle group of a class from $H_j(U'_*(T))$
maps to zero on the right by the first hypothesis. It therefore
comes from $H_{j+1}(T')$. The second hypothesis and naturality
give \eqref{eq:metric-auxiliary-vanishing}.

Take $r_K=s_K/(2c_YM)$ and $s=2c_Yd_Y(a,b)$. Since $Ms<s_K$,
Lemma~\ref{lem:metric-preimages} at $s$ and $Ms$ gives the two
hypotheses of \eqref{eq:metric-auxiliary-vanishing} for
$T=T_s$, $T'=T_{Ms}$ and $T''=T_{M^2s}$.

Quasiconvexity of $Y$ gives a path in $T_s$ from $a$ to $b$.
In the coordinates of $\beta$, join $\beta(a)$ and $\beta(b)$ by
short segments in $P\cap\beta(T_s)$ to nearby dyadic points
$\beta(a')$ and $\beta(b')$, respectively. Pulling these segments
back by $\beta^{-1}$ gives $[a']=[a]$ and $[b']=[b]$ in
$H_0(A\cap T_s)$. Append the segments to the coordinate image of
the path. By compactness, the resulting path lies in $K_q$ for
all sufficiently large $q$. Choose such a $q$ for which
$\beta(a')$ and $\beta(b')$ are vertices. They lie in the same
component of $K_q$, so an edge path in $K_q$ joins them.

Lift this edge path one edge at a time and let $c\in D_1(T_s)$
be the resulting cellular chain, oriented from the lift of $a'$
to that of $b'$. Such a lift exists because each lifted edge maps
homeomorphically onto its image and the cyclic group acts
transitively on each vertex fiber. Both endpoints are fixed by
the generator $g$. Thus
\[
 \partial(uc)=(1-g)\partial c=0,\qquad
 \pi(uc)=vc
\]
in the notation of \eqref{eq:cyclic-sequences}. Under
\eqref{eq:cyclic-relative}, $vc$ corresponds to the projected
edge path modulo $A\cap T_s$. Indeed, summing the translates of
a lifted edge gives the sum of all its lifts off the axis, while
an edge on the axis occurs with coefficient $m=0$ in $\mathbb F_\ell$.
Consequently, the natural composite
\[
 H_1(U'_*(T_s))\xrightarrow{\pi_*} H_1(E_*(T_s))
 \cong H_1(T_s,A\cap T_s)
 \xrightarrow{\partial} H_0(A\cap T_s)
\]
takes $[uc]$ to $[b']-[a']=[b]-[a]$. By
\eqref{eq:metric-auxiliary-vanishing} with $j=1$, the class $[uc]$
vanishes at radius $M^2s$. By naturality, $[a]=[b]$ in
$H_0(A\cap T_{M^2s})$.

Since singular $H_0$ has one basis element per path component,
$a$ and $b$ can be joined in $A\cap T_{M^2s}$ by a path of
diameter at most $2M^2s=4c_YM^2d_Y(a,b)$.
\end{proof}

A metric space is \emph{locally doubling} if each point has a
doubling neighborhood in the induced metric. A metric space $X$
is \emph{Ahlfors $n$-regular} if for some $C\geq1$,
\[
 C^{-1}r^n\leq\mathcal H^n_X(B_X(x,r))\leq Cr^n
 \qquad(x\in X,\ 0<r\leq\diam X).
\]

\begin{proposition}\label{prop:no-metric-realization}
Let $F$ be the cover of Proposition~\ref{prop:degree-d-construction}
with $H(A_1)=A_2$, or let $F=F_4$ be as in
Proposition~\ref{prop:explicit-fourfold}. Equip both spheres with
compatible quasiconvex, linearly locally contractible metrics and
assume that the target is locally doubling. Then for any sphere
homeomorphisms $g,h$, no constant $L\geq1$ makes $h\circ F\circ g$
satisfy \eqref{eq:metric-length-inequalities}.
The same conclusion holds if both spheres carry compatible
Ahlfors $n$-regular, linearly locally contractible metrics.
\end{proposition}

\begin{proof}
Suppose that $h\circ F\circ g:(\Sn,d_X)\to(\Sn,d_Y)$ satisfies
\eqref{eq:metric-length-inequalities} with constant $L$. Set
\[
 d_X'(x,x')=d_X(g^{-1}(x),g^{-1}(x')),\qquad
 d_Y'(y,y')=d_Y(h(y),h(y')).
\]
Then $g:(\Sn,d_X)\to(\Sn,d_X')$ and
$h:(\Sn,d_Y')\to(\Sn,d_Y)$ are isometries. Hence $F$ is $L$-BLD
for $d_X',d_Y'$, which satisfy the same geometric hypotheses.

Take $b=b_D|_V$ in \eqref{eq:degree-d-two-restrictions} or
$b=a|_V$ in \eqref{eq:explicit-full-models}. In either case $F$
has two proper restrictions onto $b(V)$ with full winding models
of order two and branch-value sets $b(A_1),b(A_2)$. Apply
Proposition~\ref{prop:metric-turning} to both restrictions with
a compact neighborhood $K\subset b(V)$ of $b(o)$. Inside $K$
choose a neighborhood of $b(o)$ whose diameter is less than both
distance thresholds. Thus $A_1$ and $A_2$ have local bounded turning
at $o$ in the same metric
\[
 d(u,v)=d_Y'(b(u),b(v)).
\]
This metric induces the original topology on $V$ and is doubling
on a neighborhood of $o$. This contradicts
Proposition~\ref{prop:doubling-obstruction}.

For the last assertion, each sphere is compact, hence proper,
and its Hausdorff $n$-measure is doubling by Ahlfors regularity.
For each sphere $X$ enlarge its contractibility constant $\lambda$
so that $\diam X/\lambda<r_*$. Since $X$ is homeomorphic to the
standard sphere, Basso, Marti and Wenger
\cite[Corollary~1.6]{BassoMartiWenger2025} give a weak
$1$-Poincar\'e inequality on $X$. By Koskela
\cite[Lemma~6.1]{Koskela2003}, $X$ is quasiconvex.
The first assertion now applies.
\end{proof}

\begin{corollary}\label{cor:fixed-target-necessary}
Let $n\geq3$, $m\geq2$ and let $h:\Sn\to\Sn$ be a homeomorphism.
Suppose that for some compatible quasiconvex, linearly locally
contractible source metric and the round target metric,
$h\circ W_m$ satisfies \eqref{eq:metric-length-inequalities}.
Then $A=h(P^*)$ has bounded turning. More precisely, there exists
$C\geq1$ such that any $a,b\in A$ can be joined by a path
$\gamma\subset A$ with $\diam\gamma\leq C d(a,b)$ in the round metric.
\end{corollary}

\begin{proof}
If $h$ reverses orientation, postcompose it with a reflection of
the round target sphere. This preserves
\eqref{eq:metric-length-inequalities} and carries $A$ isometrically
onto the new branch-value set. We may therefore assume that $h$
preserves orientation. For $y\in P$, a small Euclidean ball $B$
centered at $y$ satisfies $W_m^{-1}(B)=B$. Thus
$(h\circ W_m)|_B:B\to h(B)$ is a proper surjection with a full
winding model. At $\infty$ the same argument applies in inversion
coordinates, since inversion commutes with $W_m$.
Proposition~\ref{prop:metric-turning} gives local bounded turning
at every point of $A$.

Choose a finite open cover of $A$ by neighborhoods with turning
constants $C_i$ and let $\delta>0$ be a Lebesgue number. Pairs at
distance less than $\delta$ lie in one such neighborhood. Since
$A$ is homeomorphic to $\mathbb S^{n-2}$ and $n\geq3$, it is path
connected. For the remaining pairs any joining path in $A$ has
diameter at most $\diam A$. Thus we may take
$C=\max\{\max_i C_i,\diam A/\delta\}$.
\end{proof}

\subsection{Homology estimates for nested open sets}
\label{subsec:metric-homology}

For Euclidean balls, contractibility of $T_r$ gives the
isomorphisms in \eqref{eq:cyclic-ball-homology}. In
Lemma~\ref{lem:metric-preimages} only the inclusions into larger
balls and their full preimages are known to be null-homotopic.
For the next result it suffices that these inclusions induce zero
on reduced homology.

\begin{proposition}\label{prop:metric-homology}
Let $p:U\to V$ have a full winding model of order $m\geq2$, put
$A=p(B_p)$ and fix a prime $\ell\mid m$. Let $(T_r)_{0<r<R}$
be an increasing family of open subsets of $V$ containing a common
point $a\in A$, and put $X_r=p^{-1}(T_r)$. Suppose that for some
$M>1$ and every $0<r<R/M$ the inclusions
\[
 T_r\hookrightarrow T_{Mr},\qquad X_r\hookrightarrow X_{Mr}
\]
induce zero on reduced homology over $\mathbb F_\ell$ in every
degree. Then for every $i\geq0$ and $0<r<R/M^{2n+1}$ the
inclusion induces the zero map
\begin{equation}\label{eq:metric-homological-vanishing}
 \widetilde H_i(A\cap T_r;\mathbb F_\ell)
 \longrightarrow
 \widetilde H_i(A\cap T_{M^{2n+1}r};\mathbb F_\ell).
\end{equation}
If $m=2$, the inclusion $A\cap T_r\hookrightarrow A\cap T_{M^3r}$
induces zero on reduced homology in every degree for
$0<r<R/M^3$.
\end{proposition}

\begin{proof}
Use coefficients in $\mathbb F_\ell$ and write $U'_s=U'_*(T_s)$
and $E_s=E_*(T_s)$. Applying \eqref{eq:metric-auxiliary-vanishing}
to $T_s\subset T_{Ms}\subset T_{M^2s}$ gives
\[
 H_j(U'_s)\longrightarrow H_j(U'_{M^2s})
 \quad\text{is zero for }j\geq1,\quad 0<s<R/M^2.
\]
By \eqref{eq:cyclic-relative}, the reduced exact sequence of the
pair $(T_{Mr},A\cap T_{Mr})$ contains the natural exact row
\[
 H_{i+1}(E_{Mr})\longrightarrow \widetilde H_i(A\cap T_{Mr})
 \longrightarrow \widetilde H_i(T_{Mr}).
\]
The image of a class from $\widetilde H_i(A\cap T_r)$ maps to zero
on the right by hypothesis, so it lifts to $H_{i+1}(E_{Mr})$.

If $m=2$, then $\ell=2$ and $E_s=U'_s$. The lift therefore
vanishes at radius $M^3r$ whenever $M^3r<R$. For general $m$ and
$0\leq i<n$, apply Lemma~\ref{lem:homology-descent} with
$j=i+1$ and $\eta=M^2$, starting at $Mr$. The lift vanishes at
radius
\[
 (M^2)^{n-i}Mr=M^{2(n-i)+1}r\leq M^{2n+1}r<R.
\]
For $i\geq n$, $H_{i+1}(E_{Mr})=0$ since the complex vanishes
above degree $n$. Naturality of the boundary maps proves both
assertions.
\end{proof}

\subsection{Filling radii on a rotational cusp}
\label{subsec:rotational-cusp}

Local bounded turning controls fillings in degree zero. On the
quasiconvex cusp below, a section at height $t$ has diameter
$2t^2$, but every filling of its fundamental class in the cusp must
reach the tip, at distance at least $t$ from the section. All balls in this
subsection are open Euclidean balls.

\begin{proposition}\label{prop:rotational-cusp}
Let $n\geq4$, put $k=n-2$ and define
\begin{equation}\label{eq:rotational-cusp}
 A=\{(t^2\omega,t,0):t\geq0,\ \omega\in\mathbb S^{k-1}\}
 \subset\R^k\times\R\times\R.
\end{equation}
Then $A$ is an ambiently flat, uniformly porous and quasiconvex
copy of $\R^k$ in $\R^n$. In particular, $A$ has bounded turning.
For $0<t<1/6$ put
\[
 S_t=\{(t^2\omega,t,0):\omega\in\mathbb S^{k-1}\},\qquad
 a_t=(t^2e_1,t,0),\qquad r_t=3t^2,
\]
where $e_1$ is the first coordinate vector in $\R^k$.
For a field $\mathbb F$ and $R\geq r_t$, denote by $[S_t]$ the
image of the fundamental class of $S_t$ under inclusion into
$A\cap B(a_t,R)$. Then
\begin{equation}\label{eq:cusp-filling-radius}
 [S_t]=0\ \text{in }\widetilde H_{n-3}(A\cap B(a_t,R);\mathbb F)
 \quad\Longleftrightarrow\quad R>t\sqrt{1+t^2}.
\end{equation}
Consequently, for each fixed $C\geq1$ and all sufficiently small
$t>0$, inclusion induces a nonzero homomorphism
\begin{equation}\label{eq:cusp-nonvanishing}
 \widetilde H_{n-3}(A\cap B(a_t,r_t);\mathbb F)
 \longrightarrow
 \widetilde H_{n-3}(A\cap B(a_t,Cr_t);\mathbb F).
\end{equation}
\end{proposition}

\begin{proof}
The homeomorphism
\[
 H(u,s,v)=(u,s+\sqrt{|u|},v)
\]
takes $\R^k\times\{(0,0)\}$ onto $A$. Its inverse subtracts
$\sqrt{|u|}$ from the second coordinate. Replacing $\sqrt{|u|}$
by $\theta\sqrt{|u|}$, $0\leq\theta\leq1$, gives an isotopy from
the identity to $H$, so $H$ preserves orientation. Since $A$ lies
in the hyperplane $v=0$, for every $a\in A$ and $r>0$ we have
\[
 B(a+(r/2)e_v,r/4)\subset B(a,r)\setminus A,
\]
where $e_v$ is the unit vector in the last coordinate direction.
Thus $A$ is uniformly porous.

For $x=(s^2\eta,s,0)$ and $y=(t^2\omega,t,0)$ with $0\leq s\leq t$,
write $\delta=|x-y|$. Then
\[
 \delta^2=(t-s)^2+(t^2-s^2)^2+s^2t^2|\omega-\eta|^2.
\]
Since $k\geq2$, we can first follow a shortest spherical arc at
height $s$ from direction $\eta$ to direction $\omega$. Its length
is at most $(\pi/2)s^2|\omega-\eta|\leq(\pi/2)\delta$, and it is
constant if $s=0$. Next follow the generator
$\tau\mapsto(\tau^2\omega,\tau,0)$ from $s$ to $t$. Its length is
\[
 \int_s^t\sqrt{1+4\tau^2}\,d\tau
 \leq(t-s)+(t^2-s^2)\leq\sqrt2\,\delta.
\]
Thus $A$ is $(\pi/2+\sqrt2)$-quasiconvex.

Fix $0<t<1/6$. Since $\diam S_t=2t^2<r_t=3t^2<|a_t|$,
$S_t\subset B(a_t,r_t)$. If $r_t\leq R\leq |a_t|$, the open ball
$B(a_t,R)$ omits the origin, even when $R=|a_t|$. The composition
\[
 S_t\hookrightarrow A\cap B(a_t,R)
 \longrightarrow\mathbb S^{k-1},\qquad
 (u,s,0)\longmapsto u/|u|
\]
is a homeomorphism. Hence the inclusion sends the fundamental class
of $S_t$ to a nonzero class over every field.

Conversely, suppose $R>|a_t|=t\sqrt{1+t^2}$. Projection onto the
first $k$ coordinates identifies the cap
\[
 D_t=\{(s^2\omega,s,0):0\leq s\leq t,\ \omega\in\mathbb S^{k-1}\}
\]
with the closed $k$-ball of radius $t^2$, taking $S_t$ to its
boundary. For $0\leq s\leq t$,
\[
 \begin{aligned}
 |(s^2\omega,s,0)-a_t|^2
 &\leq (s^2+t^2)^2+(s-t)^2\\
 &\leq\max\{t^4+t^2,4t^4\}=t^4+t^2<R^2.
 \end{aligned}
\]
Indeed, the first upper bound has second derivative
$12s^2+4t^2+2>0$ in $s$, and $4t^4\leq t^4+t^2$ for $t<1/6$.
Thus $D_t\subset A\cap B(a_t,R)$ fills $S_t$, proving
\eqref{eq:cusp-filling-radius}. The infimum of the admissible
radii is $|a_t|$. Since
\[
 \frac{t\sqrt{1+t^2}}{r_t}=\frac{\sqrt{1+t^2}}{3t}
 \longrightarrow\infty\qquad(t\downarrow0)
\]
for every fixed $C\geq1$ we have $Cr_t\leq |a_t|$ for all
sufficiently small $t$. Hence the inclusion in
\eqref{eq:cusp-nonvanishing} sends $[S_t]$ to a nonzero class.
\end{proof}

\begin{corollary}\label{cor:cusp-fixed-target}
For every $n\geq4$ and $m\geq2$ there exists an orientation-preserving
homeomorphism $H:\R^n\to\R^n$ such that $p_0=H\circ W_m$ is a
proper branched cover with a uniformly porous, quasiconvex
branch-value set. For every domain $D\subseteq\R^n$ and every
homeomorphism $g:D\to\R^n$, the map $p_0\circ g$ fails to be
quasiregular.
\end{corollary}

\begin{proof}
Put $k=n-2$ and use the identification
$\C\times\R^k\to\R^k\times\R\times\R$ given by
$(s+iv,u)\mapsto(u,s,v)$. Then
$W_m$ winds the $(s,v)$-plane and fixes $\R^k\times\{(0,0)\}$.
Take $H$ from the proof of Proposition~\ref{prop:rotational-cusp}.
The map $p_0=H\circ W_m$ is a proper branched cover of degree $m$
with branch-value set $A$ as in that proposition.

Suppose $p_0\circ g$ were quasiregular. It is a proper surjection
with the same branch-value set and has the full winding model
$\alpha=g$, $\beta=H^{-1}$ and $O=\R^n$. Choose a prime $\ell\mid m$
and apply Theorem~\ref{thm:homological-vanishing} with
$K=\overline B(0,1)$ and $i=n-3$. For the resulting $C$ and $r_K$,
choose $t>0$ so small that $a_t\in K$, $r_t<r_K$ and
\eqref{eq:cusp-nonvanishing} holds over $\mathbb F_\ell$ with this
$C$. This contradicts \eqref{eq:main-homology-vanishing}.
\end{proof}

Corollary~\ref{cor:cusp-fixed-target} concerns changes of source
coordinates alone. A change of target coordinates gives the
quasiregular representative $H^{-1}\circ p_0=W_m$.

In the original coordinates, the full preimages of balls centered
at $a_t$ admit no uniform contraction estimate as $t\downarrow0$.
Suppose there
were $M>1$, $R>0$ and $t_0>0$ such that, for every $0<t<t_0$
and $0<r<R/M$, the inclusion
\[
 p_0^{-1}(B(a_t,r))\hookrightarrow p_0^{-1}(B(a_t,Mr))
\]
were null-homotopic. Fix a prime $\ell\mid m$ and put
$C=M^{2n+1}$. Choose $0<t<\min\{t_0,1/6\}$ small enough
that $Cr_t<R$ and \eqref{eq:cusp-nonvanishing} holds over
$\mathbb F_\ell$. For this $t$, take $T_r=B(a_t,r)$. The
inclusions of full preimages induce zero on reduced homology by
assumption, and the target balls are contractible. Applying
Proposition~\ref{prop:metric-homology} at $r=r_t$ contradicts
\eqref{eq:cusp-nonvanishing}.

\section*{ AI Usage Statement}
During the preparation of this manuscript, the authors
used ChatGPT 6 Pro (OpenAI) to assist in checking the
mathematical proofs and improving the language and
clarity of the exposition.

The authors critically reviewed all AI-generated
suggestions and independently verified the mathematical
arguments. The authors take full responsibility for
the correctness of the mathematical results and the
accuracy and integrity of the final manuscript.

\begingroup
\linespread{1}
\endgroup

\end{document}